\documentclass[11pt,letterpaper]{article}
\usepackage[T1]{fontenc}
\usepackage{lmodern}
\usepackage[margin=1.01in,top=.98in,bottom=.97in,headheight=23pt,headsep=17pt,footskip=29pt]{geometry}
\usepackage{amsmath,amssymb,amsthm,mathtools,bm,microtype,booktabs}
\usepackage{xcolor,tikz,fancyhdr,caption}
\usetikzlibrary{arrows.meta,calc,plotmarks}
\usepackage{hyperref}
\definecolor{Ink}{HTML}{17324B}
\definecolor{Sea}{HTML}{007567}
\definecolor{Rust}{HTML}{AE481E}
\definecolor{Blue}{HTML}{245B99}
\definecolor{Dim}{HTML}{45586B}
\definecolor{Hair}{HTML}{B5C8D3}
\hypersetup{colorlinks=true,linkcolor=Blue,citecolor=Sea,urlcolor=Blue,
pdftitle={Scale-Invariant Solutions of Overdetermined Linear Systems},
pdfauthor={Mark H. Holmes},
pdfsubject={Convergence and characterization of scale-invariant fits for linear systems},
pdfkeywords={weighted least squares, Tyler's estimator, leverage scores, volume sampling}}
\renewcommand{\headrule}{\hbox to\headwidth{\color{Hair}\leaders\hrule height .5pt\hfill}}
\fancypagestyle{first}{\fancyhead{}\renewcommand{\headrule}{}}
\newtheorem{theorem}{Theorem}[section]
\newtheorem{lemma}[theorem]{Lemma}
\newtheorem{corollary}[theorem]{Corollary}
\newtheorem{proposition}[theorem]{Proposition}
\numberwithin{equation}{section}
\newcommand{\RR}{\mathbb R}
\newcommand{\AAc}{\mathbf A}
\newcommand{\BB}{\mathbf B}
\newcommand{\CC}{\mathbf C}
\newcommand{\DD}{\mathbf D}
\newcommand{\GG}{\mathbf G}
\newcommand{\II}{\mathbf I}
\newcommand{\LL}{\mathbf L}
\newcommand{\MM}{\mathbf M}
\newcommand{\QQ}{\mathbf Q}
\newcommand{\RRm}{\mathbf R}
\newcommand{\TT}{\mathbf T}
\newcommand{\WW}{\mathbf W}
\newcommand{\av}{\mathbf a}
\newcommand{\bv}{\mathbf b}
\newcommand{\cv}{\mathbf c}
\newcommand{\pv}{\mathbf p}
\newcommand{\qv}{\mathbf q}
\newcommand{\rv}{\mathbf r}
\newcommand{\sv}{\mathbf s}
\newcommand{\uv}{\mathbf u}
\newcommand{\wv}{\mathbf w}
\newcommand{\xv}{\mathbf x}
\newcommand{\yv}{\mathbf y}
\newcommand{\zv}{\mathbf z}
\newcommand{\one}{\mathbf 1}
\newcommand{\rk}{\rho}
\newcommand{\ind}{\bm\chi}
\newcommand{\basis}{\mathcal B}
\newcommand{\poly}{\mathcal P}
\newcommand{\suppset}{\mathcal S}
\newcommand{\exposed}{\mathcal F}
\newcommand{\tr}{^{\mathsf T}}
\newcommand{\kld}[2]{D\!\left(#1\middle\|#2\right)}
\DeclareMathOperator{\diag}{diag}
\DeclareMathOperator{\rank}{rank}
\DeclareMathOperator{\conv}{conv}
\DeclareMathOperator{\trace}{tr}
\DeclareMathOperator*{\argmin}{arg\,min}
\newcommand{\PP}{\mathbf P}
\newcommand{\ev}{\mathbf e}
\newcommand{\topic}[1]{\par\medskip\noindent{\bfseries\color{Ink}#1}\enspace}

\newcounter{example}
\newcommand{\examplelead}{\par\addvspace{.8\baselineskip}\noindent}
\newcommand{\examplehead}[1]{{\bfseries\color{Ink}#1}\par\nobreak\smallskip\nobreak\noindent\ignorespaces}
\newcommand{\exampleend}{\unskip\nobreak\hfill\mbox{\color{Sea}$\lozenge$}\par
  \addvspace{.5\baselineskip}}
\newcommand{\examplebookmark}[1]{%
  \ifnum\value{subsection}>0\relax
    \addcontentsline{toc}{subsubsection}{#1}%
  \else
    \addcontentsline{toc}{subsection}{#1}%
  \fi}
\newenvironment{example}[1]{\examplelead\refstepcounter{example}%
  \examplebookmark{Example \theexample. #1}%
  \examplehead{Example~\theexample\enspace #1}}{\exampleend}
\newenvironment{continuedexample}[2]{\examplelead\phantomsection
  \examplebookmark{Example \ref{#1} (continued). #2}%
  \examplehead{Example~\ref{#1} (continued)\enspace #2}}{\exampleend}
\begin{document}
\thispagestyle{first}
\noindent{\fontsize{21}{25}\selectfont\bfseries\color{Ink}Scale-Invariant Solutions of\\[2pt]Overdetermined Linear Systems\par}
\vspace{8pt}
\noindent{\large\bfseries Mark H. Holmes}\par
\noindent Rensselaer Polytechnic Institute\par
\vspace{2pt}
\noindent{\color{Hair}\rule{\linewidth}{.75pt}}\par
\noindent\textbf{Abstract.}
Multiplying one equation of an inconsistent system by a nonzero constant can change the least-squares solution. We seek a fit that is invariant under independent rescalings of the equations and equivariant under invertible changes of coordinates in the unknowns. We measure distances to the hyperplanes defined by the equations and update the metric by Tyler's iteration. Although the trace-normalized metric can approach a singular matrix, we prove that the entire map from the right-hand side to the fitted unknowns converges for every design of full column rank with nonzero rows. Its limit is independent of the positive starting weights. Among weighted least-squares operators and their limits, it uniquely minimizes the variance of the leverage scores. We characterize the limit by a probability distribution on square subsystems. Row ranks determine whether the operator error decays geometrically or has exact order $1/k$. The same ranks specify a sequence of smaller fits that recovers the limit. An exact perturbation identity describes the effect of changing the coefficients when two fits have matching leverages.


\section{Introduction}\label{sec:intro}
Consider the three equations $3x=1$, $2x=-1$, $x=5$.  Ordinary least squares gives $x=3/7$. However, writing the last equation as $5x=25$ multiplies its squared residual by $25$ and changes the solution to $x=63/19$. For one unknown we can avoid this ambiguity by averaging the individual solutions, since rescaling an equation leaves its solution unchanged. Here the average $\frac13\left(\frac13-\frac12+5\right)=\frac{29}{18}$ minimizes the sum of squared distances to the three points.  With several unknowns each equation defines a hyperplane. The same idea suggests minimizing the sum of squared distances to the hyperplanes. 

Rescaling an equation leaves its hyperplane unchanged, but the distances depend on how you measure length.  To explain, write $\av_i\tr\xv=b_i$, $1\le i\le n$, or $\AAc\xv=\bv$. We assume $\AAc$ has $n>m$ rows, $m$ independent columns, and no zero row. We seek a linear rule $\xv=\LL_\AAc\bv$. Column $i$ of the $m\times n$ \emph{fitting operator} $\LL_\AAc$ gives the change in $\xv$ when only $b_i$ increases by one.  We want $\LL_\AAc$ to recover consistent solutions, to give the same answer when we rescale the equations, and to express that answer in the new coordinates when $\xv=\TT\zv$. Thus
\[
 \LL_{\AAc}\AAc=\II,\qquad
 \LL_{\DD\AAc}\DD=\LL_{\AAc},\qquad
 \LL_{\AAc\TT}=\TT^{-1}\LL_{\AAc},
\]
where $\DD$ is any invertible diagonal matrix and $\TT$ is nonsingular. The second $\DD$ in the middle identity rescales the right-hand side.

Suppose that you begin with Euclidean distance. Dividing equation $i$ by $\|\av_i\|_2$ gives $\qv_i\tr\xv=c_i$, whose absolute residual is the distance to the hyperplane. With $\BB$ the matrix of rows $\qv_i\tr$, ordinary least squares applied to $\BB\xv=\cv$ gives the first fit,
\[
 \GG_1=\sum_{i=1}^n\qv_i\qv_i\tr=\BB\tr\BB,\qquad
 \xv_1=\GG_1^{-1}\sum_{i=1}^n\qv_i c_i=\LL_1\bv.
\]
This fit is invariant under rescaling the equations, yet changing the units of one unknown can alter it even after conversion back (Example~\ref{ex:lines}). The Gram matrix $\GG_1$ suggests another way to measure length. For a displacement $\zv$, the squared length $\zv\tr\GG_1\zv=\|\BB\zv\|_2^2$ measures the change in all the normalized left-hand sides. Using this metric reweights the squared Euclidean distances, giving a new fit and a new Gram matrix. Repeating this calculation gives a sequence of fitting operators $\LL_k$ (Section~\ref{sec:update}).

This matrix update is a scale multiple of the one Tyler \cite{tyler} introduced to estimate the shape of a multivariate distribution about a fixed center. His \emph{scatter matrix} describes the relative spread in different directions. Here the observations are the normals $\av_i$. Their directions determine the weights on the squared distances at each step, independently of $\bv$.

A difficulty arises when some equations lose weight relative to others. At each step we can scale the weights to sum to one without changing the fit. If some weights tend to zero, the limiting sum of squares may have infinitely many minimizers, even though the minimizer at each step is unique. Do the successive fits nevertheless converge? If so, what singles out one of these minimizers? Section~\ref{sec:convergence} answers both questions.

\subsection{What is known and what is proved}

Madhavan and Makwana \cite[p.~2]{madhavan} minimize a sum of squared Euclidean distances to the hyperplanes, with a prescribed weight for each distance. Our first fit is the equal-weight case of their criterion. Each subsequent fit uses the same criterion with weights determined by the preceding Gram matrix. Thus if Tyler's update leaves the metric unchanged, the weights and hence the fit also remain unchanged.

Whether a positive definite fixed point exists depends on the number $N(V)$ of normals in each nonzero proper subspace $V$ \cite{franks,tyler}. We compare the number of normals per dimension in $V$, namely $N(V)/\dim V$, with the corresponding ratio $n/m$ in the full space (Section~\ref{sec:update}).

In robust subspace recovery this comparison helps identify a subspace containing an unusually large fraction of the observations \cite{zhang}. Suppose $V$ is the unique maximizer of $N(V)/\dim V$ among these subspaces. Lerman and Zhang \cite[Theorem~4]{lz} prove that if this maximum is at least $n/m$, the trace-normalized scatter matrix converges to a singular matrix with range $V$. This includes the critical case of equality.

The singular limit thus identifies $V$, but how do we recover the fit in directions perpendicular to $V$? A determinantal identity from least squares and volume sampling \cite{bental,volume} lets us follow the fit directly. Choose a nonsingular subsystem of $m$ equations with probability proportional to its squared determinant times the product of its row weights. The expected solution is the weighted fit. Each subsystem determines all $m$ unknowns, even if it must include equations whose relative weights tend to zero.

The probability of selecting equation $i$ is its \emph{leverage}. Since each subsystem uses $m$ rows, the mean leverage is $m/n$. By \eqref{eq:weight}, a row with leverage below the mean gains weight at the next step and one above the mean loses weight. Can all rows be made equally likely to occur?

Work on radial isotropic position and frame scaling \cite{radial,frame} addresses the more general question of which leverages one can achieve by scaling the rows. Even the uniform choice can be impossible. If three of five lines in the plane are parallel, an independent pair contains at most one of the three. Equal leverages would require an expected count of $3(2/5)>1$.

\topic{Does the fit converge?}
The failure to attain equal leverages does not prevent convergence. Theorem~\ref{th:limit} proves that the subsystem probabilities and the entire fitting operator converge for every design under our standing assumptions, including ties for the densest subspace. The limit $\LL_\AAc=\lim_{k\to\infty}\LL_k$ is independent of the positive starting weights and has all three properties above (Proposition~\ref{pr:equiv}).

Each leverage is the expected value of an indicator that records whether a row is selected. This connects the update to generalized iterative scaling \cite{csi,gis}, a method for adjusting probabilities to realize prescribed averages. A determinant inequality (Lemma~\ref{le:det}) justifies a step in the log weights $m$ times as long as the classical step.

\topic{What selects the limit?}
Balancing the frequencies with which rows occur in independent subsystems is a classical problem \cite{fujishige,schoot,tamir,truong}. For our fitting problem, Theorem~\ref{th:optimal} shows that $\LL_\AAc$ uniquely minimizes the variance of the leverages among weighted least-squares operators and their limits. Example~\ref{ex:five} explains why the class matters.

Knowing how often each row occurs need not tell us how often particular rows occur together. Among distributions with the optimal frequencies, Theorem~\ref{th:limit} selects the one closest in relative entropy to the distribution proportional to squared determinants.

\topic{How fast is convergence?}
The rate depends on which subsystems lose all their probability. For each fixed design Theorem~\ref{th:rates} gives a geometric bound or matching upper and lower bounds of order $1/k$ on the operator error. The slow case occurs precisely when a subsystem ties for the smallest product of limiting leverages but its probability tends to zero. A singular limiting metric alone does not determine the rate. We compare this result with rates for Tyler's statistical objective \cite{cederberg} and for balancing rows and columns of a nonnegative matrix \cite{wang,wangsharp}.

\topic{How can we find the fit?}
In the slow case we can bypass the original iteration by solving smaller systems in succession. Each can be solved directly or with geometric convergence. In layered least squares the order of solution is given in advance \cite{kitahara}. Theorem~\ref{th:blocks} derives it from the row ranks. A related ordering arises in operator scaling. Hirai and Sakabe \cite[Theorem~4.27 and the discussion following its proof]{hirai} describe the limit of a gradient flow in terms of a Dulmage--Mendelsohn decomposition. Section~\ref{sec:dm} shows how their subspace construction reduces to our row-rank calculation and why recovering the fit also requires the couplings between blocks.

\topic{How sensitive is the fit?}
For changes in the coefficients, Section~\ref{sec:examples} gives an exact perturbation identity for two fits with matching leverages. Three lines suffice to show why stopping after a fixed number of steps can still leave the fit highly sensitive to these changes. For errors in the right-hand side, Section~\ref{sec:application} shows how balancing the leverages can limit the effect of a single measurement error. We illustrate this minimax property on a network of elevation measurements.

\section{Distances to the equations}\label{sec:metric}
Consider $\AAc\xv=\bv$, where $\AAc\in\RR^{n\times m}$ has full column rank, $n>m$, and each row $\av_i\tr$ is nonzero. When the system is inconsistent, how should we measure the error in a proposed solution? Our starting observation is that multiplying equation $i$ by a nonzero scalar leaves its hyperplane
\[
  H_i=\{\yv\in\RR^m:\av_i\tr\yv=b_i\}
\]
unchanged. This suggests measuring the error by the distance from $\xv$ to $H_i$.

Let $\MM$ be symmetric and positive definite, and put $\|\zv\|_{\MM}^2=\zv\tr\MM\zv$. In this norm the nearest point of $H_i$ to $\xv$ is
\[
  \yv_i=\xv-\frac{\av_i\tr\xv-b_i}{\av_i\tr\MM^{-1}\av_i}\,\MM^{-1}\av_i.
\]
Indeed, substitution gives $\av_i\tr\yv_i=b_i$. If $\mathbf v$ is parallel to $H_i$, then $\av_i\tr\mathbf v=0$, so $(\xv-\yv_i)\tr\MM\mathbf v=0$. Thus the correction is $\MM$-orthogonal to the hyperplane. By the Pythagorean theorem every other point on $H_i$ is farther away. Adding the squared lengths of the corrections gives our error function
\begin{equation}\label{eq:metric}
  E_{\MM}(\xv)=\sum_{i=1}^n
       \frac{(\av_i\tr\xv-b_i)^2}{\av_i\tr\MM^{-1}\av_i}.
\end{equation}
Multiplying equation $i$ by $\lambda_i\ne0$ multiplies the numerator and denominator by $\lambda_i^2$. Thus the value of $E_{\MM}$ is unchanged. Multiplying $\MM$ by a common positive factor multiplies $E_{\MM}$ by that factor and leaves its minimizer unchanged.

\topic{Normalizing an equation.}
For Euclidean distance, $\MM=\II$. Put
\[
 s_i=\|\av_i\|_2,\qquad \qv_i=\av_i/s_i,\qquad c_i=b_i/s_i .
\]
The \emph{normalized equations} are $\qv_i\tr\xv=c_i$. Each normal now has length one and each right-hand side has been divided by the same number as its row. With $\BB$ the matrix of rows $\qv_i\tr$, these equations are $\BB\xv=\cv$. They describe the original hyperplanes. The absolute residual $|\qv_i\tr\xv-c_i|$ is precisely the Euclidean distance to $H_i$.

\topic{A second choice of length.}
The normal equations for the first fit involve the Gram matrix $\GG_1=\BB\tr\BB$. For any displacement $\zv$,
\[
           \zv\tr\GG_1\zv=\|\BB\zv\|_2^2=\sum_i(\qv_i\tr\zv)^2 .
\]
The last sum measures how much \emph{all} the normalized left-hand sides change when we move by $\zv$. It is positive for $\zv\ne0$ by the rank assumption. We can therefore use $\GG_1$ to measure the distance to each hyperplane.

This choice has a geometric interpretation. For Euclidean distance we ask how far we must move $\xv$ to satisfy equation $i$. With $\GG_1$ we ask how little we can change the vector of \emph{all} normalized predictions $\BB\xv$ while satisfying equation $i$. Two displacements of equal Euclidean length can now have quite different costs.

\subsection*{From the first fit to the second}
Substitute $\MM=\II$ and $\MM=\GG_1$ in \eqref{eq:metric}. Since $\av_i=s_i\qv_i$ and $b_i=s_i c_i$, the factor $s_i^2$ cancels in each term. The two error functions are
\begin{align}
 E_{\II}(\xv)&=\|\BB\xv-\cv\|_2^2,\label{eq:euclidean}\\
 E_{\GG_1}(\xv)&=\sum_{i=1}^n\frac{(\qv_i\tr\xv-c_i)^2}{r_{1,i}},
 \qquad r_{1,i}=\qv_i\tr\GG_1^{-1}\qv_i.\label{eq:svd}
\end{align}
We call the minimizer $\xv_1$ of \eqref{eq:euclidean} the \emph{Euclidean fit} and the minimizer $\xv_2$ of \eqref{eq:svd} the \emph{SVD fit}.

All the denominators in \eqref{eq:svd} can be found from the first fit. Indeed, $\BB\xv_1=\PP\cv$, where $\PP=\BB\GG_1^{-1}\BB\tr$ is the orthogonal projector onto the column space of $\BB$. Its $i$th diagonal entry, $r_{1,i}$, is called the \emph{leverage score} of row $i$. Increasing $c_i$ by one increases its own fitted value by $r_{1,i}$. If $\BB=\mathbf U\bm\Sigma\mathbf V\tr$ is a thin singular value decomposition, then $\PP=\mathbf U\mathbf U\tr$. Thus $r_{1,i}$ is the squared length of row $i$ of $\mathbf U$.

A thin QR factorization $\BB=\QQ\RRm$ gives $\PP=\QQ\QQ\tr$ and the same scores from the rows of $\QQ$. It also gives a geometric derivation of \eqref{eq:svd}. In the variables $\zv=\RRm\xv$ the equations become $\QQ\zv=\cv$. The residual of equation $i$ is unchanged and the squared length of its new normal is $r_{1,i}$. Summing squared Euclidean distances in the $\zv$ coordinates therefore gives \eqref{eq:svd}.

\begin{example}{Three lines}\label{ex:lines}
Take $x=0$, $y=0$ and $2x+y=2$. Dividing the third equation by $\sqrt5$ gives
\[
 \BB=\begin{pmatrix}1&0\\0&1\\2/\sqrt5&1/\sqrt5\end{pmatrix},
 \qquad \cv=\begin{pmatrix}0\\0\\2/\sqrt5\end{pmatrix},
 \qquad \GG_1=\frac15\begin{pmatrix}9&2\\2&6\end{pmatrix}.
\]
Minimizing \eqref{eq:euclidean} gives $\xv_1=(2/5,1/5)\tr$. The leverage scores are $3/5,9/10,1/2$. Thus \eqref{eq:svd} multiplies the squared residuals of the \emph{normalized} equations by $5/3,10/9,2$, respectively. In particular, the last equation has already been divided by $\sqrt5$. Its contribution is $2[(2x+y-2)/\sqrt5]^2$. We minimize
\[
          \frac53 x^2+\frac{10}{9}y^2+\frac25(2x+y-2)^2
\]
and obtain $\xv_2=(12/29,9/29)\tr$.
Figure~\ref{fig:centroid} shows how the fit moves from $\xv_1$ to $\xv_2$ and then approaches the centroid $\xv_*$ of the triangle. We shall see why the centroid occurs in Section~\ref{sec:simplex}.
\begin{center}
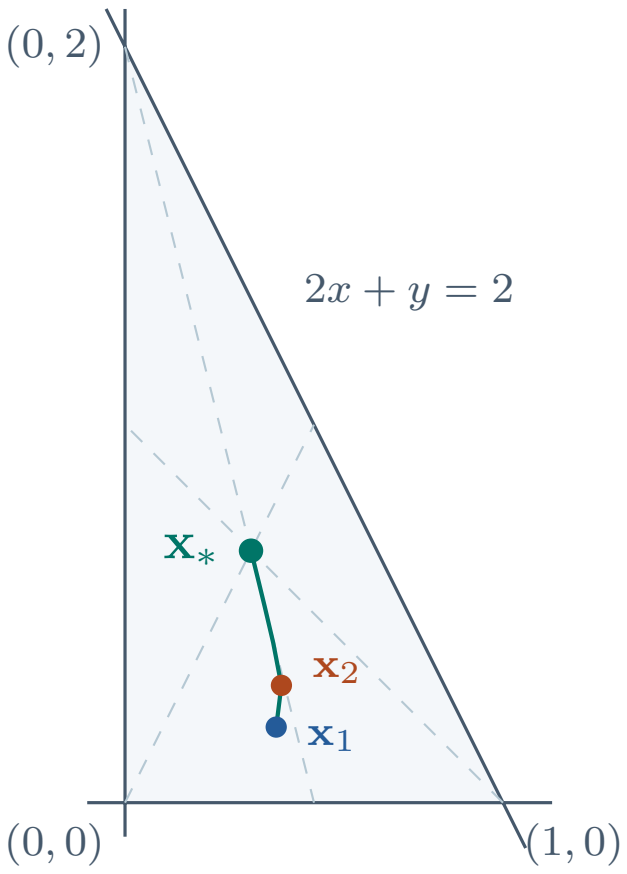
\begin{minipage}{\linewidth}\centering
\begin{tikzpicture}[font=\small]
\begin{scope}[x=2.5cm,y=2.5cm]
 \fill[Blue!5] (0,0)--(1,0)--(0,2)--cycle;
 \draw[Dim,semithick] (-.10,0)--(1.13,0) (0,-.09)--(0,2.10) (-.05,2.1)--(1.06,-.12);
 \draw[Hair,dashed] (0,0)--(.5,1) (1,0)--(0,1) (0,2)--(.5,0);
 \node[left,Dim] at (0,2) {\scriptsize $(0,2)$};
 \node[below left,Dim] at (0,0) {\scriptsize $(0,0)$};
 \node[below right,Dim] at (1,0) {\scriptsize $(1,0)$};
 \node[above right,Dim] at (.42,1.25) {\scriptsize $2x+y=2$};
 \draw[Sea,thick] (.4,.2)--(.41379,.31034)--(.39193,.42363)--(.36977,.51807)--(.35396,.58305)--(.34436,.62206)--(1/3,2/3);
 \fill[Blue] (.4,.2) circle (2pt);
 \fill[Rust] (.41379,.31034) circle (2pt);
 \fill[Sea] (1/3,2/3) circle (2.3pt);
 \node[Sea,left=2pt] at (1/3,2/3) {$\xv_*$};
 \node[Blue,right=2pt] at (.4,.17) {\scriptsize $\xv_1$};
 \node[Rust,right=2pt] at (.41379,.35) {\scriptsize $\xv_2$};
\end{scope}
\end{tikzpicture}
\captionof{figure}{The three lines of Example~\ref{ex:lines}. The dashed medians meet at the limiting fit $(1/3,2/3)$. The solid path shows the first six fits and their limit.}\label{fig:centroid}
\end{minipage}\end{center}
To see the effect of units, set $u=2x$. The lines become $u=0$, $y=0$ and $u+y=2$. Starting afresh with Euclidean distance gives $u=y=1/2$, or $(x,y)=(1/4,1/2)$, different from $\xv_1$. In the limit the two calculations agree when expressed in the same units.

The three scores have mean $2/3$ at both steps. Recomputing them for the second fit gives
\[
 \rv_1=(3/5,9/10,1/2)\tr,\qquad
 \rv_2=(34,49,33)\tr/58 .
\]
The largest and smallest scores have moved closer together. Even though the first row gains weight relative to the second, its leverage falls from $3/5$ to $34/58$. Section~\ref{sec:char} explains in what sense the scores become more nearly equal.
\end{example}
\topic{What should we repeat?}
Madhavan and Makwana \cite[p.~2]{madhavan} minimize a weighted sum of squared Euclidean distances with specified weights. In \eqref{eq:euclidean} the weights are all one. In \eqref{eq:svd} they are $1/r_{1,i}$, determined by the first fit. The more influence a row has on its own prediction, the less weight we give its normalized residual.

To minimize \eqref{eq:svd}, divide both sides of normalized equation $i$ by $\sqrt{r_{1,i}}$ and solve by ordinary least squares. The new system has its own Gram matrix and its own leverages. If the leverages are still unequal, apply the same operation to the new system. Divide both sides of each \emph{current} equation by the square root of its \emph{current} leverage and refit. Normalizing every row to Euclidean length one again would undo the reweighting.
\subsection{Updating the metric and the fit}\label{sec:update}
We describe the repetition using weights on the original equations. For a vector $\wv$ of strictly positive weights, write $\WW=\diag(\wv)$ and put
\begin{equation}\label{eq:WL}
 \GG(\wv)=\AAc\tr\WW\AAc,\qquad
 \LL(\wv)=\GG(\wv)^{-1}\AAc\tr\WW.
\end{equation}
Thus $\LL(\wv)\bv$ minimizes $\sum_i w_i(\av_i\tr\xv-b_i)^2$. When the choice of coefficient matrix matters we write $\LL_\AAc(\wv)$. At step $k$, $\wv_k$ has entries $w_{k,i}$, and $\GG_k$, $\LL_k$, $\WW_k$ denote the corresponding matrices.

Starting with a positive definite $\MM_0$, compute for $k=1,2,\ldots$
\begin{equation}\label{eq:Ty}
 \boxed{\quad w_{k,i}=\frac{1}{\av_i\tr\MM_{k-1}^{-1}\av_i},\qquad
 \MM_k=\frac mn\,\GG_k,\qquad
 \xv_k=\LL_k\bv.\quad}
\end{equation}
The first formula reads off the weights in \eqref{eq:metric}. The second forms the next metric from the rows $\sqrt{w_{k,i}}\av_i\tr$. Together they give Tyler's scatter iteration for observations $\av_i$ about the origin \cite{franks,tyler}. The third formula uses the same row multipliers on $\bv$ and gives the minimizer of $E_{\MM_{k-1}}$. The rank assumption makes each $\GG_k$ positive definite. The factor $m/n$ is conventional in Tyler's update. It makes no difference to a fit because $\MM_k$ and $\GG_k$ differ only by a scalar.

For $\MM_0=\II$ we have $w_{1,i}=1/s_i^2$, $\GG_1=\BB\tr\BB$ and $w_{2,i}=(m/n)/(s_i^2r_{1,i})$. Thus the first two steps minimize \eqref{eq:euclidean} and \eqref{eq:svd}, respectively.
Rescaling equation $i$ by $\lambda_i\ne0$ divides $w_{k,i}$ by $\lambda_i^2$ for the same initial metric. This cancels the factor $\lambda_i^2$ in both $\av_i\av_i\tr$ and $\av_i b_i$, so every finite fit is invariant.

\topic{A formula using only the current leverages.}
For a weighted fit, define
\begin{equation}\label{eq:lev}
 \rv=\diag(\AAc\LL(\wv)),\qquad r_i=w_i\av_i\tr\GG(\wv)^{-1}\av_i .
\end{equation}
The matrix $\AAc\LL(\wv)$ need not be symmetric, but conjugating it by $\WW^{1/2}$ gives the orthogonal projector onto the columns of $\WW^{1/2}\AAc$ without changing the diagonal. Thus $0<r_i\le1$ and $\sum_i r_i=m$. At step $k$ write this vector as $\rv_k$. Substitution in \eqref{eq:Ty} gives
\begin{equation}\label{eq:weight}
 w_{k+1,i}=\frac mn\,\frac{w_{k,i}}{r_{k,i}} .
\end{equation}
This is precisely the repeated division described above, since the multiplier on each side of an equation is the square root of its weight. A row with leverage below the mean $m/n$ gains weight and one above the mean loses weight.

\subsection*{When can the leverages be made equal?}
Equation~\eqref{eq:weight} can be started at \emph{any} $\wv_1>0$. A positive fixed point must have $r_i=m/n$ for every $i$. If that happens, $\MM=(m/n)\GG(\wv)$ generates the same weights in \eqref{eq:Ty}. A positive definite matrix that reproduces itself in this update is called a \emph{Tyler shape}. We identify shapes that differ only by a positive scalar.

Why might a fixed point fail to exist? Suppose that several normals lie on a single line. No independent set of rows can contain two of them. Once we interpret leverage as probability of selection, their total leverage can be at most one. In a two-variable system with five equations, three parallel normals would require a total of $3(2/5)>1$ if the leverages were equal. Example~\ref{ex:five} returns to this obstruction. The next condition extends the same count to subspaces of any dimension.

For a subspace $V\subseteq\RR^m$, let $N(V)$ count the normals $\av_i$ lying in $V$, counting repeated equations separately. A positive definite Tyler shape exists and is unique up to scale precisely when
\begin{equation}\label{eq:strict}
           N(V)<\frac nm\dim V
       \qquad\text{for every nonzero proper subspace }V.
\end{equation}
We call a design satisfying \eqref{eq:strict} \emph{strict}. If the count exceeds the right side for any $V$, there is no such shape. The equality case requires more care. Suppose the weak inequality holds everywhere, with equality for at least one nonzero proper $V$. A shape exists precisely when, for each such $V$, all the normals outside $V$ lie in a complementary subspace. Here a complement $V'$ satisfies $\RR^m=V\oplus V'$ and need not be orthogonal to $V$. When a shape exists in this equality case it is nonunique even up to scale. These criteria are stated in Franks and Moitra \cite[Theorem~2.1]{franks}.

\topic{Four lines.}
Consider the equations
\begin{equation}\label{eq:fourlines}
             x=1,\qquad x=3,\qquad x+y=0,\qquad x-y=0.
\end{equation}
Two of the four normals lie on the $x$-axis, so equality holds there in \eqref{eq:strict}. The remaining normals $(1,1)\tr$ and $(1,-1)\tr$ do not lie on a common line. Hence there is no positive definite fixed matrix.

Starting with $\MM_0=\II$ gives weights proportional to $(2k,2k,1,1)$ at step $k$ (Example~\ref{ex:parallel}). Scaling the weights to sum to one gives the limiting sum of squares $\tfrac12(x-1)^2+\tfrac12(x-3)^2$. Every point on the line $x=2$ minimizes it. Yet the last two equations determine $y$ at every step. Replacing their right-hand sides by $b_3$ and $b_4$ gives $y_k=(b_3-b_4)/2$, however small their relative weights become.

By comparison, if the last two normals both lie on the $y$-axis, any positive diagonal matrix is fixed. The two coordinates are then determined by separate averages, regardless of which diagonal matrix we use.

\topic{Changing coordinates.}
For a fixed initial metric, we have already checked invariance under rescaling each equation. A change of variables $\xv=\TT\zv$ requires more care. The same squared length expressed in the new variables has matrix $\TT\tr\MM_0\TT$. Starting both calculations at the identity generally gives different first fits after conversion to common units. If the limiting fit is independent of the starting metric, this difficulty disappears.

\topic{The question left by the fixed-point test.}
The test describes the matrix in the distance function. What we need for the original equations is the product $\LL_k=\GG_k^{-1}\AAc\tr\WW_k$. Passing to the limit in its factors separately would require inverting a matrix that may lose rank after normalization. Instead, we shall write $\LL_k$ as a weighted average of fixed matrices. The averaging coefficients lie between zero and one, even when the ratios $w_{k,i}/w_{k,j}$ are unbounded.

\section{Convergence without a nonsingular limiting metric}\label{sec:convergence}
\subsection{A distribution on square subsystems}
A square subsystem that determines all $m$ unknowns will be called a \emph{basis}. We label it by the set $J$ of indices of its equations. Write $\AAc_J$ and $\bv_J$ for the corresponding rows and data, in increasing index order, and let $\basis$ be the collection of all $J$ of size $m$ with $\det\AAc_J\ne0$. We record both the solution of the subsystem and the rows used to obtain it by writing
\[
  \LL_J\bv=\AAc_J^{-1}\bv_J,\qquad
  (\ind_J)_i=\begin{cases}1 & i\in J,\\ 0 & i\notin J.\end{cases}
\]
Here $\LL_J$ acts on all $n$ data values, ignoring those outside $J$. The vector $\ind_J$ is called the incidence vector of $J$.

Choose a basis at random, giving greater weight to sets of rows that span a larger volume after row scaling. More precisely, the squared volume for rows $\sqrt{w_i}\av_i\tr$, $i\in J$, is $d_J\prod_{i\in J}w_i$, where
\begin{equation}\label{eq:prob}
 d_J=\det(\AAc_J)^2,\quad
 p_J(\wv)=\frac{d_J\prod_{i\in J}w_i}{Z(\wv)},\qquad
 Z(\wv)=\det\GG(\wv)=\sum_{J\in\basis}d_J\prod_{i\in J}w_i .
\end{equation}
The last equality follows by applying the Cauchy--Binet formula to $(\WW^{1/2}\AAc)\tr(\WW^{1/2}\AAc)$. The numbers $p_J(\wv)$ therefore sum to one. We write $\pv(\wv)$ for this distribution. Averaging the solution operators and the incidence vectors with these probabilities gives
\begin{equation}\label{eq:averages}
 \LL(\wv)=\sum_{J\in\basis}p_J(\wv)\LL_J,\qquad
 \rv=\sum_{J\in\basis}p_J(\wv)\ind_J.
\end{equation}
The first is the determinantal representation of least squares \cite{bental,volume}. For a short proof, replace column $j$ of $\AAc$ by $\bv$ to form $\CC$. Cramer's rule gives the $j$th fitted coefficient as $\det(\AAc\tr\WW\CC)/Z(\wv)$. Expanding the numerator by Cauchy--Binet gives the claimed average since
$\det(\CC_J)/\det(\AAc_J)=(\LL_J\bv)_j$ on $\basis$, while the terms with $\det\AAc_J=0$ vanish. Taking the diagonal after multiplication by $\AAc$ proves the second identity. In fact $(\AAc\LL_J)_{ii}$ is one for a selected equation and zero for an omitted one. Thus the leverage $r_i$ is the probability that the subsystem includes row $i$.

\begin{continuedexample}{ex:lines}{The intersections as possible solutions}
For the three lines of Figure~\ref{fig:centroid}, the squared determinants of the normalized pairs $12,13,23$ are $1,1/5,4/5$. Their sum is $2$, so their probabilities at the first step are $1/2,1/10,2/5$. The intersections are $(0,0),(0,2),(1,0)$, respectively. The first identity in \eqref{eq:averages} now reads
\[
 \xv_1=\tfrac12\binom00+\tfrac1{10}\binom02+\tfrac25\binom10
           =\binom{2/5}{1/5}.
\]
The second gives $r_{1,1}=1/2+1/10=3/5$ because the first equation occurs in pairs $12$ and $13$. In the same way we recover $9/10$ and $1/2$ for the other two rows.
\end{continuedexample}

\subsection*{Row probabilities and subsystem probabilities}
Allow \emph{any} probability distribution $\pv$ on $\basis$ for the moment. The vector $\rv(\pv)=\sum_Jp_J\ind_J$ lists the probabilities of including each row separately. We call these the \emph{marginal probabilities}, or marginals. For the special distribution in \eqref{eq:prob} they are precisely the leverages. In particular $\rv_k=\rv(\pv_k)$ when $\pv_k=\pv(\wv_k)$.

Which marginals can occur? They are exactly the convex combinations of the incidence vectors. We denote this set by $\poly$, the \emph{basis polytope}, and single out one of its points,
\[
 \poly=\conv\{\ind_J:J\in\basis\},\qquad
 \rv_*=\argmin_{\rv\in\poly}\sum_{i=1}^n r_i\log r_i .
\]
We use natural logarithms and set $0\log0=0$. The sum of the $r_i$ is always $m$, since a basis has $m$ members. With only this sum prescribed, strict convexity gives the unique minimum at $r_i=m/n$. The constraint $\rv\in\poly$ allows for situations in which the rows cannot be used equally often.

The second choice concerns \emph{whole} bases. Different distributions can have the same marginals. To compare them we use relative entropy, also called the Kullback--Leibler divergence. For nonnegative vectors of equal total mass define
\[
       \kld{\uv}{\mathbf v}=\sum_{i:u_i>0}u_i\log(u_i/v_i),
\]
with value $+\infty$ if any indicated $v_i$ vanishes. The double bar separates the two arguments. This quantity is nonnegative and vanishes precisely when the vectors agree, by $\log s\le s-1$. We use it for probability vectors of mass one and for marginal vectors of mass $m$.

\begin{theorem}[Limit of the fitting operator]\label{th:limit}
Start \eqref{eq:weight} at any $\wv_1>0$. The distributions $\pv_k=\pv(\wv_k)$ converge to
\begin{equation}\label{eq:pstar}
 \pv_*=\argmin_{\pv:\,\rv(\pv)=\rv_*}\kld{\pv}{\pv^0},
 \qquad p_J^0=\frac{d_J}{\sum_{K\in\basis}d_K},
\end{equation}
where the minimum is over probability distributions on $\basis$. Consequently
\begin{equation}\label{eq:limit}
 \LL_k\longrightarrow \LL_*=\sum_Jp_{*,J}\LL_J,
 \qquad \xv_k\longrightarrow\xv_*:=\LL_*\bv .
\end{equation}
Neither limit depends on the starting weights. Some $p_{*,J}$ may vanish.
\end{theorem}

\noindent The reference distribution $\pv^0$ is the one obtained from unit weights, even if the iteration begins elsewhere. First, the pattern of independent sets determines $\rv_*$. Next, the determinants in $\pv^0$ decide how to distribute probability among bases while preserving these marginals. In Example~\ref{ex:lines}, equal marginals of $2/3$ already force all three pair probabilities to be $1/3$. With more equations the second minimization can matter, as the survey network in Example~\ref{ex:survey} will illustrate.

To return to the question in Section~\ref{sec:intro}, put $\widehat w_{k,i}=w_{k,i}/\sum_j w_{k,j}$. Along any subsequence on which the normalized weights converge, the inequality
\[
  \sum_i \widehat w_{k,i}(\av_i\tr\xv_k-b_i)^2
  \le \sum_i \widehat w_{k,i}(\av_i\tr\xv-b_i)^2
  \qquad\text{for every }\xv
\]
passes to the limit. Thus $\xv_*$ minimizes the limiting sum of squares. Even when there are infinitely many minimizers, \eqref{eq:limit} specifies which one the iteration selects.

The conclusion concerns every $\bv$ simultaneously. In particular $\LL_k\AAc=\LL_*\AAc=\II$, since every subsystem gives the exact solution when the equations are consistent.

\subsection{Proof of Theorem~\ref{th:limit}}
\noindent We first derive a necessary condition for a basis to have positive probability at the limit. Then we show that each update reduces a relative entropy by at least the error in the marginals, measured by another relative entropy. The last step identifies the limiting distribution.

The uniquely defined $\rv_*$ is strictly positive. In fact every nonzero row extends to a basis, so $\rv(\pv^0)>0$. Moving from a point having a zero coordinate toward $\rv(\pv^0)$ gives right derivative $-\infty$ for $\sum_i r_i\log r_i$. Since every point of $\poly$ has sum $m$, first-order optimality at $\rv_*$ gives
\begin{equation}\label{eq:face}
 g_J:=\sum_{i\in J}\log r_{*,i}-\sum_i r_{*,i}\log r_{*,i}\ \ge 0
 \qquad(J\in\basis).
\end{equation}
Every distribution with marginal vector $\rv_*$ is supported on
$\exposed=\{J:g_J=0\}$, since its average of $g_J$ vanishes.
The left side of \eqref{eq:face} is the directional derivative toward $\ind_J$, since the constant part of the gradient cancels. A zero derivative is necessary for positive limiting probability. Section~\ref{sec:rate} explains why it need not be sufficient.

We next bound the normalization required after an update. The determinant in \eqref{eq:prob} lets us replace a sum of products by a power of a sum.

\begin{lemma}\label{le:det}
For $\pv=\pv(\wv)$, $\rv=\rv(\pv)$ and $t_i>0$,
\begin{equation}\label{eq:agm}
 \sum_J p_J\prod_{i\in J}t_i
 \ \le\ \left(\frac1m\sum_i r_it_i\right)^m .
\end{equation}
The same inequality holds for every limit of such distributions.
\end{lemma}
\begin{proof}
Set $\uv_i=\sqrt{w_i}\,\GG(\wv)^{-1/2}\av_i$. By \eqref{eq:prob} the left side is
$\det(\sum_i t_i\uv_i\uv_i\tr)$. The trace of this matrix is $\sum_i t_i\|\uv_i\|_2^2=\sum_i t_ir_i$. Apply the arithmetic--geometric mean inequality to the eigenvalues, then use continuity.
\end{proof}

\topic{Why this step size works.}
Let $\bar r=m/n$. For a distribution on $m$-element sets with positive marginals $r_i$, consider the update
\begin{equation}\label{eq:scale}
 p_J^+=\frac{p_J}{Z_\eta}\prod_{i\in J}(\bar r/r_i)^\eta,\qquad
 Z_\eta=\sum_J p_J\prod_{i\in J}(\bar r/r_i)^\eta.
\end{equation}
To prescribe equal marginals, take the $n$ functions $f_i(J)=(\ind_J)_i/m$. They sum to one on each set, have means $r_i/m$ and have target means $1/n$. In generalized iterative scaling \cite{gis}, the target mean divided by the current mean is raised to the power $f_i(J)$ \cite[eq.~(12)]{csi}. Hence $\eta=1/m$. For this step, the arithmetic--geometric mean inequality gives
\[
 Z_{1/m}\le \sum_Jp_J\,\frac1m\sum_{i\in J}\bar r/r_i=1 .
\]
By \eqref{eq:weight} and \eqref{eq:prob} our update has $\eta=1$. The increment in each log weight is $m$ times the classical one, up to a common additive constant. This compares step lengths only. Lemma~\ref{le:det} with $t_i=\bar r/r_i$ gives $Z_1\le1$ for this longer step. More generally, \eqref{eq:agm} says that the $m$th root of the generating polynomial on the left lies below its tangent plane at $\one$. This is the $\alpha=1$ case of the criterion for entropic independence in Anari et al.\ \cite[Theorem~4]{entropy}, with one-element probabilities $r_i/m$.

\begin{example}{A two-cycle for the longer step}\label{ex:cycle}
To see why the determinant structure matters, allow only the sets $\{1,2\}$ and $\{3,4\}$, with probabilities $a,1-a$ and $0<a<1$. The classical step gives $(1/2,1/2)$. The longer step interchanges the probabilities and thus produces a two-cycle when $a\ne1/2$. These two sets cannot be all the bases of a rank-two matrix. A nonzero third row must be independent of at least one of the first two.
\end{example}

\begin{proof}[Proof of Theorem \ref{th:limit}]
If the target $\bar r\one$ is infeasible, we need a stronger bound on $Z_1$. We give a single argument for both cases. At step $k$, \eqref{eq:face} implies
\[
  \prod_{i\in J}\frac{\bar r}{r_{*,i}}
     \le \exp\bigl(-\kld{\rv_*}{\bar r\one}\bigr)
       \qquad(J\in\basis).
\]
Insert $r_{*,i}$ in the numerator and denominator of each factor in \eqref{eq:scale}. Apply this inequality and then Lemma~\ref{le:det} with $t_i=r_{*,i}/r_{k,i}$ to obtain
\begin{equation}\label{eq:normbound}
 Z_1\le e^{-\kld{\rv_*}{\bar r\one}}
      \sum_J p_{k,J}\prod_{i\in J}\frac{r_{*,i}}{r_{k,i}}
      \le e^{-\kld{\rv_*}{\bar r\one}} .
\end{equation}
The last step uses $\sum_i r_{k,i}t_i=m$. Take any distribution $\qv$ with $\rv(\qv)=\rv_*$. Averaging $\log(p_{k,J}/p_{k+1,J})$ with respect to $\qv$ gives
\begin{equation}\label{eq:descent}
 \kld{\qv}{\pv_{k+1}}-\kld{\qv}{\pv_k}
 =\sum_i r_{*,i}\log(r_{k,i}/\bar r)+\log Z_1
 \ \le\ -\kld{\rv_*}{\rv_k}.
\end{equation}

The left side of \eqref{eq:descent} telescopes on summation. Relative entropy is nonnegative, so $\sum_k\kld{\rv_*}{\rv_k}<\infty$. To pass from this estimate to convergence, note that $(s\log s)''=1/s\ge1$ for $0<s\le1$. Taylor's inequality, summed over coordinates of equal-mass vectors in $[0,1]^n$, yields
\[
     \kld{\uv}{\mathbf v}\ge \tfrac12\|\uv-\mathbf v\|_2^2 .
\]
The endpoint cases follow by continuity or the convention for infinite divergence. Hence $\rv_k\to\rv_*$.

The probability vectors lie in a compact simplex. Choose a convergent subsequence $\pv_{k_j}\to\bar{\pv}$. Its marginals must equal $\rv_*$. Now take $\qv=\bar{\pv}$ in \eqref{eq:descent}. The sequence $\kld{\bar{\pv}}{\pv_k}$ is nonincreasing and tends to zero along the chosen subsequence, since only the positive entries of $\bar{\pv}$ occur in the sum. It therefore tends to zero along the full sequence. The same quadratic bound gives $\pv_k\to\bar{\pv}$.

It remains to explain the appearance of unit weights in \eqref{eq:pstar}. Equation~\eqref{eq:prob} gives
\[
  \log(p_{k,J}/p^0_J)=\log\!\left(\frac{\sum_K d_K}{Z(\wv_k)}\right)
                       +\sum_{i\in J}\log w_{k,i}.
\]
Let $\qv$ be any distribution with marginal $\rv_*$. The average of the right-hand side depends only on the marginals, so it is the same under $\qv$ and $\bar{\pv}$. Consequently
\[
 \kld{\qv}{\pv^0}-\kld{\bar{\pv}}{\pv^0}
 =\kld{\qv}{\pv_k}-\kld{\bar{\pv}}{\pv_k}\ge -\kld{\bar{\pv}}{\pv_k}.
\]
The rightmost term tends to zero. Thus $\bar{\pv}$ minimizes \eqref{eq:pstar}, and strict convexity makes it the unique minimizer. Passing to the limit in the finite sum \eqref{eq:averages} proves \eqref{eq:limit}.
\end{proof}

\section{What selects the limiting solution?}\label{sec:char}
The criterion in Theorem~\ref{th:limit} involves probabilities of whole subsystems. We now give a characterization using just $n$ numbers. For a rule $\xv=\LL\bv$, the vector of fitted data is $\AAc\LL\bv$. Its $i$th entry changes by $(\AAc\LL)_{ii}$ when $b_i$ alone increases by one. How evenly can these $n$ responses be distributed?

Call a rule \emph{exact} if it recovers the solution for every consistent right-hand side, that is, if $\LL\AAc=\II$. We first restrict attention to weighted least squares and all its limits. The resulting class is
\[
    \mathcal L=\overline{\{\LL(\wv):\wv>0\}} .
\]
The bar denotes closure in any matrix norm. We include limits because the ratios of weights can diverge, as in the four-line system \eqref{eq:fourlines}. All the operators in $\mathcal L$ are exact. Within this class the diagonal of $\AAc\LL$ determines the whole rule. The key fact is that nearby marginals imply nearby subsystem probabilities.

\begin{lemma}[Separation by the marginals]\label{le:separate}
There is a finite constant $C_{\basis}$ such that for any two distributions $\pv,\qv$ in the closure of $\{\pv(\wv):\wv>0\}$,
\begin{equation}\label{eq:separate}
       \|\pv-\qv\|_1\le C_{\basis}\|\rv(\pv)-\rv(\qv)\|_2 .
\end{equation}
\end{lemma}
\begin{proof}
First take two distributions from positive weights $\wv$ and $\mathbf v$. The determinants cancel in the ratio, giving
\[
  \log(p_J/q_J)=\log(Z(\mathbf v)/Z(\wv))
                       +\sum_{i\in J}\log(w_i/v_i).
\]
This is an affine function of $\ind_J$. If the distributions differ, its sign strictly separates the vertices for which $p_J>q_J$ from those for which $p_J<q_J$. The two convex hulls are therefore disjoint.

There are only finitely many pairs of nonempty disjoint hulls of subsets of our vertices. Each pair has positive distance by compactness, so the smallest distance $\delta$ is positive. Such pairs exist since $n>m$ and every row belongs to a basis. The positive and negative parts of $\pv-\qv$ each have mass $a=\|\pv-\qv\|_1/2$. Dividing each part by $a$ gives two probability distributions. Their averages of $\ind_J$ lie in the respective convex hulls, so $\|\rv(\pv)-\rv(\qv)\|_2\ge a\delta$. Take $C_{\basis}=2/\delta$ and pass to limits.
\end{proof}

At the level of marginals, a classical result says that a single vector minimizes a whole family of convex measures of dispersion. This is the least-majorization property of a polymatroid base \cite{fujishige,schoot,tamir}. In the present setting the relevant combinatorial information is simply which row sets are independent, called the \emph{row matroid} of $\AAc$. We give an elementary proof for this setting and use Lemma~\ref{le:separate} to pass from the optimal diagonal to a unique operator in $\mathcal L$.
\begin{theorem}[Least dispersion of the leverages]\label{th:optimal}
The operator $\LL_*$ uniquely minimizes
\begin{equation}\label{eq:minvar}
 \sum_{i=1}^n\big((\AAc\LL)_{ii}-m/n\big)^2
 \quad\text{over }\LL\in\mathcal L .
\end{equation}
The same operator uniquely minimizes $\sum_i f((\AAc\LL)_{ii})$ for any continuous strictly convex $f$ on $[0,1]$ differentiable on $(0,1)$ with finite left derivative at $1$.
\end{theorem}
\begin{proof}
Equation~\eqref{eq:face} says that each basis with positive limiting probability has minimum total cost when row $i$ costs $\log r_{*,i}$. What matters for this minimum is the ordering of the costs, including ties. To see why, let $\lambda_1<\dots<\lambda_K$ be the distinct costs and $I_h$ the rows costing at most $\lambda_h$. Charge each of the $m$ selected rows $\lambda_K$, then refund each difference $\lambda_{h+1}-\lambda_h$ on rows in $I_h$. The cost of a basis $J$ is
\[
 m\lambda_K-\sum_{h=1}^{K-1}(\lambda_{h+1}-\lambda_h)\,|J\cap I_h|,
 \qquad |J\cap I_h|\le\rank\AAc_{I_h},
\]
All the bounds on the right can be attained simultaneously. Scan the rows in order of increasing cost, retaining a row whenever it is independent of the rows already retained. Once $I_h$ has been scanned, every rejected row of $I_h$ is in the span of the retained ones. The scan has therefore selected exactly $\rank\AAc_{I_h}$ rows from $I_h$. Since every cost difference is positive, attaining each bound is both necessary and sufficient for minimum cost.

Replacing $\log r_{*,i}$ by $f'(r_{*,i})$ preserves the ordering and the ties (at $1$, $f'$ is the left derivative). Averaging the resulting minimum-cost bases shows that
the gradient at $\rv_*$ satisfies
\[
   \sum_i f'(r_{*,i})(r_i-r_{*,i})\ge0\qquad (\rv\in\poly).
\]
Strict convexity gives uniqueness of the marginal. Every $\LL\in\mathcal L$ is represented by a limiting distribution by compactness and \eqref{eq:averages}. Lemma~\ref{le:separate} makes that distribution unique at $\rv_*$, hence also the operator.
\end{proof}

\topic{One step averages the leverages.}
There is also a direct way to see why \eqref{eq:weight} reduces dispersion. We show that each new leverage is a weighted average of the current ones, with the same total weight assigned to each old value across the averages. Given $\wv$ and its leverages $\rv$ from \eqref{eq:lev}, set
\[
   \uv_i=\sqrt{w_i/r_i}\,\GG(\wv)^{-1/2}\av_i,\qquad
   \CC=\sum_j\uv_j\uv_j\tr,\qquad
   T_{ij}=(\uv_i\tr\CC^{-1/2}\uv_j)^2 .
\]
Then $\|\uv_i\|_2=1$ and $\sum_j r_j\uv_j\uv_j\tr=\II$. By \eqref{eq:weight} and \eqref{eq:lev} the next leverage is $r_i^+=\uv_i\tr\CC^{-1}\uv_i$. Hence
\[
   \sum_j T_{ij}=1,\qquad
   \sum_j T_{ij}r_j=\uv_i\tr\CC^{-1}\uv_i=r_i^+.
\]
Thus $\TT$ is symmetric and doubly stochastic, and $\rv^+=\TT\rv$. For every convex $f$, applying Jensen's inequality to each row and then using the column sums gives $\sum_i f(r_i^+)\le\sum_i f(r_i)$.

\subsection{Equal leverage, subspace counts and coordinate changes}\label{sec:invariance}
Theorem~\ref{th:optimal} gives a precise meaning to spreading the influence of the equations as evenly as possible. It makes no assumption on measurement noise. To see when the minimum in \eqref{eq:minvar} is zero, we must distinguish equality of the leverages \emph{in the limit} from equality at finite positive weights.

\begin{corollary}\label{cor:equal}
All limiting leverages equal $m/n$ if and only if
\begin{equation}\label{eq:weak}
      N(V)\le (n/m)\dim V
      \quad\text{for every subspace }V\subseteq\RR^m .
\end{equation}
A positive definite fixed metric exists if and only if these uniform leverages can be attained with finite, strictly positive weights. Whenever such a metric exists, every positive definite fixed metric gives the same fit, namely $\xv_*$.
\end{corollary}
\begin{proof}
For any index set $I$ write $\rk(I)=\rank\AAc_I$, with $\rk(\varnothing)=0$. In any basis at most $\rk(I)$ members of $I$ can be selected. Taking expectations gives $\sum_{i\in I}r_i\le\rk(I)$ for all $\rv\in\poly$. With $I$ the rows whose normals lie in $V$, equal marginals therefore require $(m/n)N(V)\le\dim V$.

Conversely, given $I$, use its row span for $V$ in \eqref{eq:weak} to obtain $(m/n)|I|\le\rk(I)$. Now choose any linear cost and order the rows as in the proof of Theorem~\ref{th:optimal}. The uniform vector $(m/n)\one$ has total $m$ and contributes $(m/n)|I_h|$ to each prefix $I_h$. The greedy basis contributes $\rk(I_h)$, which is at least as large. Hence its total cost, after all refunds, is at most the cost of the uniform vector. If the uniform vector lay outside $\poly$, a separating hyperplane would give a linear cost strictly smaller there than anywhere on $\poly$. This contradiction proves feasibility, and the objective in \eqref{eq:minvar} is then zero.

If $r_i=m/n$ for all $i$, then $\MM=(m/n)\GG(\wv)$ reproduces $\wv$ in \eqref{eq:Ty}. Conversely a fixed metric gives such weights. A metric fixed only up to a scalar is fixed exactly, since the trace of $\MM^{-1}$ times its update is $m$. Theorem~\ref{th:limit} applied to constant weights gives the final assertion.
\end{proof}
\noindent The equivalence between the rank inequalities and a distribution with equal inclusion probabilities is also the uniform density criterion of Devriendt and Mulas \cite[Theorem~1.1]{uniform}. Franks and Moitra \cite[Theorem~2.1]{franks} give \eqref{eq:weak} as the criterion for solving Tyler's fixed-point equation to every positive accuracy. Here the criterion identifies the diagonal of the limiting fit, including when the fixed-point equation cannot be solved exactly.

\topic{When is equality attained at a finite scaling?}
The weak inequalities place the uniform vector in $\poly$. Positive finite weights realize precisely the marginals in its relative interior, meaning the interior taken within the smallest affine space containing $\poly$ \cite{radial,frame}. For example, equality in \eqref{eq:weak} forces the \emph{average} number of rows selected from $V$ to equal the maximum $\dim V$. Every basis of positive probability must therefore attain this maximum. If even one basis does not, positive weights cannot give uniform leverages, since \eqref{eq:prob} assigns positive probability to every basis.

\topic{The effect of rewriting a system.}
We can now verify the requirements of Section~\ref{sec:intro} together with two other natural operations. Substitute $\xv=\uv+\TT\zv$, rescale the equations by $\DD$, and permute them by $\bm\Pi$. The next assertion says that the rule applied to the transformed system gives the coordinates $\zv$ of the same fitted point.

\begin{proposition}[Equivariance]\label{pr:equiv}
Write $\xv_*(\AAc,\bv)=\LL_*\bv$. Let $\DD$ be invertible diagonal, $\bm\Pi$ a row permutation, $\TT$ nonsingular and $\uv\in\RR^m$. Then
\begin{equation}\label{eq:equiv}
 \xv_*(\bm\Pi\DD\AAc\TT,\,\bm\Pi\DD(\bv-\AAc\uv))
    =\TT^{-1}\big(\xv_*(\AAc,\bv)-\uv\big).
\end{equation}
\end{proposition}
\begin{proof}
Relabel the rows to remove $\bm\Pi$. Corresponding positive weights $w_i$ and $w_i/D_{ii}^2$ give the same leverages and transform each fit as in \eqref{eq:equiv}. Update \eqref{eq:weight} preserves this correspondence. Starting weights are immaterial to the limit.
\end{proof}

\topic{Which variance is minimized?}
The variance in Theorem~\ref{th:optimal} measures dispersion across the $n$ leverages. If $\bv$ is random with mean $\AAc\xv$, exactness is equivalent to unbiasedness for every $\xv$. Gauss--Markov theory \cite{blue} compares the variances of linear combinations of the estimated coefficients under a specified noise covariance. For positive diagonal covariance $\WW^{-1}$ its unique best linear unbiased rule is $\LL(\wv)$. Indeed, any competitor is $\LL(\wv)+\CC$ with $\CC\AAc=0$, and its covariance increases by $\CC\WW^{-1}\CC\tr$ because $\LL(\wv)\WW^{-1}\CC\tr=0$. If some $p_{*,J}=0$, Lemma~\ref{le:separate} and \eqref{eq:prob} preclude such a representation of $\LL_*$.

\begin{example}{Why the class of competitors matters}\label{ex:five}
Consider the rows $(1,0),(1,0),(1,0),(1,1),(1,-1)$. A basis uses at most one of the first three. If their total leverage is $a\le1$, the sum of the five squared leverages is at least $a^2/3+(2-a)^2/2$, minimized at $a=1$. Uniformly choosing one row from each group attains this bound on $\poly$. Thus Theorem~\ref{th:optimal} gives $\rv_*=(1/3,1/3,1/3,1/2,1/2)\tr$.

Now consider the exact rule
\[
 \LL=\begin{pmatrix}
 2/5&2/5&2/5&-1/10&-1/10\\
 0&0&0&1/2&-1/2
 \end{pmatrix}.
\]
Direct multiplication gives $\LL\AAc=\II$ and $(\AAc\LL)_{ii}=2/5$ for every $i$. The objective in \eqref{eq:minvar} drops from $1/30$ to zero. The first three entries sum to $6/5$, so this rule lies outside even the convex hull of the subsystem fits.
\end{example}

For the general question of diagonals of projections with prescribed range, see Giol et al.\ \cite[Theorem~6.3]{giol}.

\section{How fast does the fitting operator converge?}\label{sec:rate}
Theorem~\ref{th:limit} allows a basis to lose all its probability. There are two ways this happens. Recall the nonnegative numbers $g_J$ in \eqref{eq:face}, and write
\[
  \suppset=\{J:p_{*,J}>0\},\qquad \exposed=\{J:g_J=0\}.
\]
Thus $\suppset$ consists of the bases used in the limit, and $\exposed$ consists of all bases minimizing $\prod_{i\in J}r_{*,i}$. We know that $\suppset\subseteq\exposed$. A basis outside $\exposed$ loses probability because its product is too large. A basis in $\exposed\setminus\suppset$ ties for the minimum but still loses all its probability.

For example, return to the four lines in \eqref{eq:fourlines}. All four limiting leverages are $1/2$, so all five bases tie. The first two rows together have limiting leverage one, and at most one can be chosen. Hence exactly one must be chosen in the limit. The pair $\{3,4\}$ is excluded. In fact its squared determinant is $4$ and each of the four other pairs has squared determinant $1$. With weights proportional to $(2k,2k,1,1)$, the excluded pair has probability $4/(4+8k)=1/(2k+1)$. The following theorem shows how much of this example is general.

\begin{theorem}[Rate dichotomy for a fixed design]\label{th:rates}
For every $\wv_1>0$ the following alternatives hold in any matrix norm.
\begin{enumerate}
 \item If $\suppset=\exposed$, then $\|\LL_k-\LL_*\|=O(\eta^k)$ for some $0<\eta<1$.
 \item If $\suppset\subsetneq\exposed$, then $\|\LL_k-\LL_*\|=\Theta(1/k)$.
\end{enumerate}
The same alternatives hold for $\|\pv_k-\pv_*\|_1$ and $\|\rv_k-\rv_*\|_2$. Constants may depend on the design and initialization. An individual right-hand side may converge faster, including exact agreement at every step for consistent data.
\end{theorem}
\noindent Here $\Theta(1/k)$ means that for all sufficiently large $k$ the error lies between $c/k$ and $C/k$ for positive constants $c,C$. A geometric estimate includes the case where the error is identically zero. We use the Frobenius norm $\|\cdot\|_F$ for matrices in the proof. All norms in the fixed finite-dimensional spaces are equivalent.

\begin{proof}
Throughout the proof $c,C>0$ denote constants which may change from line to line, and estimates need only hold for sufficiently large $k$. The errors in $\LL_k$, $\pv_k$ and $\rv_k$ are comparable. Indeed, by \eqref{eq:averages}, \eqref{eq:lev} and Lemma~\ref{le:separate},
\begin{equation}\label{eq:equivnorm}
 \|\LL_k-\LL_*\|_F\le C\|\pv_k-\pv_*\|_1
 \le C'\|\rv_k-\rv_*\|_2
 \le C'\|\AAc\|_2\|\LL_k-\LL_*\|_F.
\end{equation}
Thus an upper or lower estimate for any one of the three errors gives the corresponding estimate for the other two.

The argument separates the decay of the total probability on discarded bases from redistribution on the surviving bases. For example, the bound $D_k=O(1/k)$ below directly gives only $\|\pv_k-\pv_*\|_1=O(k^{-1/2})$. Step 2 recovers the order $1/k$ by treating the surviving bases separately.

\smallskip\noindent\emph{Step 1. Probability outside the limiting support.}
Put $D_k=\kld{\pv_*}{\pv_k}$ and $t_k=\sum_{J\notin\suppset}p_{k,J}$. The quadratic lower bound for relative entropy used in the proof of Theorem~\ref{th:limit}, combined with \eqref{eq:descent} and Lemma~\ref{le:separate}, gives
\[
 D_{k+1}\le D_k-\tfrac12\|\rv_k-\rv_*\|_2^2
            \le D_k-c\|\pv_k-\pv_*\|_1^2 .
\]
On $\suppset$, eventually $p_{k,J}\ge p_{*,J}/2$. Summing only positive terms and using $\log x\le x-1$ gives $D_k\le 2\|\pv_k-\pv_*\|_1$. Therefore $D_{k+1}\le D_k-cD_k^2$. Taking reciprocals whenever $D_{k+1}>0$ gives $D_k=O(1/k)$. A zero error stays zero.

Condition $\pv_k$ on $\suppset$, that is, put $q_{k,J}=p_{k,J}/(1-t_k)$ for $J\in\suppset$ and zero elsewhere. Write $d_k=\kld{\pv_*}{\qv_k}$. Since $D_k=d_k-\log(1-t_k)$, we have
\begin{equation}\label{eq:leak}
              0\le t_k\le D_k=O(1/k).
\end{equation}

\noindent\emph{Step 2. Contraction on the limiting support.}
We first verify that $\qv_k$ belongs to the closure in Lemma~\ref{le:separate}. On $\suppset$, the function $J\mapsto\log(p_{j,J}/p_J^0)$ is affine in $\ind_J$. Letting $j\to\infty$ shows the same for $\log(p_{*,J}/p_J^0)$, since restrictions of affine functions form a closed linear subspace on this finite set. Subtraction shows that $\qv_k$ is obtained by multiplying each $p_{*,J}$ by $\prod_{i\in J}u_i$, for suitable $u_i>0$, and dividing by the sum. Applying these same multipliers and normalization to $\pv_j$ and letting $j\to\infty$ proves the claim by \eqref{eq:prob}.

Set $\sv_k=\rv(\qv_k)$. Conditioning removes mass $t_k$ and redistributes that much on $\suppset$. Since $\|\ind_J\|_2=\sqrt m$, we have $\|\sv_k-\rv_k\|_2\le 2\sqrt m\,t_k$. Since the product of $r_{*,i}$ is constant on $\suppset$, the conditional update multiplies $q_{k,J}$ by $\prod_{i\in J}(r_{*,i}/r_{k,i})$ and normalizes. Applying Lemma~\ref{le:det} to $\qv_k$ and then $\log u\le u-1$ yields
\begin{align*}
 d_{k+1}-d_k
 &\le -\kld{\rv_*}{\rv_k}
       +m\log\left(\frac1m\sum_i s_{k,i}\frac{r_{*,i}}{r_{k,i}}\right)\\
 &\le -\tfrac12\|\rv_k-\rv_*\|_2^2+
    \sum_i(s_{k,i}-r_{k,i})\left(\frac{r_{*,i}}{r_{k,i}}-1\right)\\
 &\le -c\|\sv_k-\rv_*\|_2^2+Ct_k^2 .
\end{align*}
The second line uses $\sum_is_{k,i}=\sum_ir_{k,i}=\sum_ir_{*,i}=m$. For the last line, the $r_{k,i}$ are eventually bounded away from zero since $\rv_k\to\rv_*>0$, so the cross term is at most $Ct_k\|\rv_k-\rv_*\|_2$. More explicitly, with $a=\|\rv_k-\rv_*\|_2$ and $b=\|\sv_k-\rv_*\|_2$, one has
\[
   -a^2/2+Ct_ka\le -a^2/4+C^2t_k^2,\qquad
   b^2\le 2a^2+8mt_k^2 .
\]
These two bounds give the asserted inequality.

On the finite set $\suppset$ all $q_{k,J}$ are eventually bounded below. The inequality $\log x\le x-1$ and Lemma~\ref{le:separate} give
\[
 d_k\le \sum_{J\in\suppset}
 \frac{(p_{*,J}-q_{k,J})^2}{q_{k,J}}\le C\|\sv_k-\rv_*\|_2^2 .
\]
Consequently there is $0<\alpha<1$ such that
\begin{equation}\label{eq:contraction}
    \sqrt{d_{k+1}}\le\alpha\sqrt{d_k}+Ct_k,\qquad
    \|\pv_k-\pv_*\|_1\le 2t_k+C\sqrt{d_k}.
\end{equation}
The second bound uses $\|\pv_k-\qv_k\|_1=2t_k$ and the quadratic lower bound for relative entropy on $\suppset$. Iterating the first bound from a fixed large index and using \eqref{eq:leak} gives $\sqrt{d_k}=O(1/k)$. Indeed, in $\sum_{j<k}\alpha^{k-1-j}t_j$ the terms with $j\le\lfloor k/2\rfloor$ contribute $O(\alpha^{k/2})$ because $t_j\le1$, while for later indices $t_j=O(1/k)$ uniformly and the remaining geometric sum is at most $1/(1-\alpha)$. Thus the full probability error is $O(1/k)$.

\medskip\noindent\emph{Step 3. Distinguishing the two rates.}
The multiplier for each basis has a limit. Indeed,
\begin{equation}\label{eq:ratio}
 \frac{p_{k+1,J}}{p_{k,J}}
 =\frac{\prod_{i\in J}r_{k,i}^{-1}}
         {\sum_K p_{k,K}\prod_{i\in K} r_{k,i}^{-1}}
 \ \longrightarrow\ \exp(-g_J),
\end{equation}
since $\rv_*>0$ and $\pv_*$ is supported on $\exposed$.

If $\suppset=\exposed$, all terms in $t_k$ decay geometrically by \eqref{eq:ratio}. The convolution in \eqref{eq:contraction} then decays geometrically as well, allowing a slightly larger ratio if needed.

If $\exposed\setminus\suppset$ is nonempty, put $e_k=\sum_{J\in\exposed\setminus\suppset}p_{k,J}>0$. Then $e_{k+1}/e_k\to1$ by \eqref{eq:ratio}, whereas $t_k-e_k=O(\gamma^k)$ for some $\gamma<1$. Choose $\max(\alpha,\gamma)<\beta<1$. Eventually $e_{k+1}\ge\beta e_k$, so $t_k=O(e_k)$. Dividing \eqref{eq:contraction} by $e_{k+1}$ gives a recurrence for $\sqrt{d_{k+1}}/e_{k+1}$ with factor $\alpha/\beta<1$ and a bounded additive term. Hence $\sqrt{d_k}=O(e_k)$ and $\|\pv_k-\pv_*\|_1=O(e_k)$.

The ratio in \eqref{eq:ratio} is a smooth function of the probability vector near $\pv_*$, since every limiting marginal is positive. For $J\in\exposed\setminus\suppset$ it equals $1+O(e_k)$. Thus $e_{k+1}\ge e_k(1-Ce_k)$, which gives
\[
       \frac1{e_{k+1}}\le \frac1{e_k}+2C
\]
for large $k$. We obtain $\|\pv_k-\pv_*\|_1\ge e_k\ge c/k$. This proves the lower bound and completes the dichotomy.
\end{proof}

\subsection{Reading the rate from the design}
A basis $J$ belongs to $\suppset$ exactly when \emph{some} distribution of marginal $\rv_*$ assigns it positive mass. The distribution $\pv_*$ proves necessity. For sufficiency, if the minimizer in \eqref{eq:pstar} were zero at such a basis, mixing it toward that distribution would give right derivative $-\infty$. With $\rv_*$ known, one can maximize $p_J$ subject to the linear marginal constraints and check whether this maximum is positive. Equation~\eqref{eq:face} gives $\exposed$. Section~\ref{sec:layers} gives a rank test.

Under \eqref{eq:weak}, $\rv_*=(m/n)\one$ and $\exposed=\basis$. A positive definite fixed metric gives a stationary distribution positive on all bases. Conversely, if $\suppset=\basis$, the affine representation in Step 2 gives $\pv_*=\pv(\wv)$ with finite positive weights. Corollary~\ref{cor:equal} then gives a fixed metric. Thus under \eqref{eq:weak} the rate is geometric exactly when every nonzero proper subspace attaining equality has a complement containing all other normals \cite[Theorem~2.1]{franks}. Otherwise it is of order $1/k$.
\topic{The critical case of Lerman and Zhang.}
Suppose $V$ is the unique nonzero proper subspace maximizing $N(V)/\dim V$ and the maximum is $n/m$, as in the boundary case of \cite[Theorem~4]{lz}. Then \eqref{eq:weak} holds, with equality at $V$. A complement $V'$ containing all the remaining normals would satisfy
\[
 N(V')=n-N(V)=\frac nm(m-\dim V)=\frac nm\dim V'.
\]
Since $0<\dim V<m$, this would give a second maximizer. Hence no such complement exists, and Theorem~\ref{th:rates} gives $\|\LL_k-\LL_*\|=\Theta(1/k)$. This rate describes the fitting operator. The corresponding question for the trace-normalized scatter matrix, raised in \cite[Section~V]{lz}, requires a separate argument. We study that matrix in a companion manuscript \cite{companion}.
\topic{Relation to matrix scaling.}
Sinkhorn iteration alternately rescales the rows and columns of a nonnegative matrix. In the square case the aim is to make each row and column sum equal to one. When such a limit exists, geometric convergence requires \emph{total support}, meaning that every positive entry belongs to some permutation of positive entries, one per row and column \cite{achilles}. There is a parallel with the distinction between $\exposed$ and $\suppset$. A positive entry may be forced to zero by the prescribed sums.

For matrices that can be balanced to arbitrary accuracy, Wang \cite{wang} obtained an $O((\log k)/k)$ bound on the sum of the absolute errors in the prescribed sums, against a known $\Omega(1/k)$ lower bound in the slow case. A subsequent preprint \cite{wangsharp} obtains the sharp $O(1/k)$ upper bound by separating entries with positive limiting mass from those losing mass. Our proof makes a related separation for bases. The quantity of interest here is the resulting error in a linear map acting on arbitrary data.

Cederberg \cite[Theorem~1]{cederberg} gives a deterministic global $O(1/k)$ bound on the gap between Tyler's statistical objective and its optimum under hypotheses that include a nonsingular optimum. Theorem~\ref{th:rates} concerns the asymptotic operator error for each fixed design. It applies even when there is no Tyler shape and gives a lower bound as well as an upper bound in the slow case.

\section{Convergence and sensitivity to the equations}\label{sec:examples}
The rate in Theorem~\ref{th:rates} describes a sequence at a fixed matrix $\AAc$. We first illustrate how adding one equation can change that rate. We then ask how the fit itself changes when the number of equations stays fixed and their coefficients vary.

\begin{example}{One additional parallel equation changes the rate}\label{ex:parallel}
Generalize the four-line example by taking $s$ parallel equations $x=b_i$, followed by
$x+y=0$ and $x-y=0$. For convenience let the mean of the first $s$ data be one. For mean $\bar b$ simply multiply the first fitted component below by $\bar b$. The system \eqref{eq:fourlines} has $s=2$ and $\bar b=2$. Start with $\MM_0=\II$. By symmetry the first $s$ weights are equal and so are the last two. Let $\theta_k$ denote a weight in the first group divided by one in the second. Discarding a common factor gives
\[
  \GG_k\ \propto\ \diag(s\theta_k+2,\,2),\qquad
  r_{\parallel}=\frac{\theta_k}{s\theta_k+2},\qquad
  r_{\pm}=\frac12+\frac1{s\theta_k+2}.
\]
The two scores are for a single parallel row and a single oblique row, respectively. By \eqref{eq:weight}, the new weight ratio is the old ratio times $r_{\pm}/r_{\parallel}$. Solving the two diagonal normal equations gives the fit, so
\begin{equation}\label{eq:family}
 \theta_1=2,\qquad \theta_{k+1}=2+\tfrac{s}{2}\theta_k,\qquad
 \xv_k=\left(\frac{s\theta_k}{s\theta_k+2},\,0\right)\tr .
\end{equation}
Solving the recurrence in \eqref{eq:family} gives the following values. For $s=2$ and $s=3$ the condition number of $\MM_k$ tends to infinity even though both components of the fit converge.

\begin{center}\begin{minipage}{\linewidth}\centering
\renewcommand{\arraystretch}{1.12}
\begin{tabular}{@{}cclcc@{}}
\toprule
$s$ & $\theta_k$ & $\xv_*\tr$ & $\|\xv_k-\xv_*\|_2$ & $\kappa_2(\MM_k)$\\
\midrule
$1$ & $4-2^{2-k}$ & $(2/3,0)$ & $\Theta(2^{-k})$ & $\to 3$\\
$2$ & $2k$ & $(1,0)$ & $1/(2k+1)$ & $2k+1$\\
$3$ & $6(3/2)^{k-1}-4$ & $(1,0)$ & $\Theta((2/3)^k)$ & $\Theta((3/2)^k)$\\
\bottomrule
\end{tabular}
\end{minipage}\end{center}
\begin{center}\begin{minipage}{\linewidth}
Figure~\ref{fig:rates} compares the errors. The two cases with a singular limiting metric have different rates.
\par\smallskip\centering
\begin{tikzpicture}[font=\small,x=0.53cm,y=0.62cm]
 \foreach \x in {1,5,10,15,20}{
   \draw[Hair!60] (\x,0)--(\x,-7);
   \node[below,Dim] at (\x,-7) {\scriptsize $\x$};
 }
 \foreach \y in {0,-1,-2,-3,-4,-5,-6,-7}{
   \draw[Hair!65] (1,\y)--(20,\y);
   \node[left,Dim] at (1,\y) {\scriptsize $10^{\y}$};
 }
 \draw[Dim] (1,0)--(1,-7)--(20,-7);
 \node[below=13pt,Dim] at (10.5,-7) {Iteration $k$};
 \node[rotate=90,Dim] at (-2.25,-3.5) {$\|\xv_k-\xv_*\|_2$};
 \draw[Blue,thick,mark=*,mark size=1.4pt] plot coordinates {(1,-0.778151) (2,-1.176091) (3,-1.518514) (4,-1.838849) (5,-2.149219) (6,-2.454845) (7,-2.758155) (8,-3.060320) (9,-3.361917) (10,-3.663230) (11,-3.964401) (12,-4.265502) (13,-4.566567) (14,-4.867615) (15,-5.168654) (16,-5.469688) (17,-5.770720) (18,-6.071751) (19,-6.372782) (20,-6.673812)};
 \draw[Sea,thick,mark=square*,mark size=1.35pt] plot coordinates {(1,-0.477121) (2,-0.698970) (3,-0.845098) (4,-0.954243) (5,-1.041393) (6,-1.113943) (7,-1.176091) (8,-1.230449) (9,-1.278754) (10,-1.322219) (11,-1.361728) (12,-1.397940) (13,-1.431364) (14,-1.462398) (15,-1.491362) (16,-1.518514) (17,-1.544068) (18,-1.568202) (19,-1.591065) (20,-1.612784)};
 \draw[Rust,thick,mark=triangle*,mark size=1.7pt] plot coordinates {(1,-0.602060) (2,-0.929419) (3,-1.183270) (4,-1.404406) (5,-1.608125) (6,-1.801704) (7,-1.989074) (8,-2.172525) (9,-2.353455) (10,-2.532742) (11,-2.710951) (12,-2.888448) (13,-3.065474) (14,-3.242187) (15,-3.418693) (16,-3.595060) (17,-3.771335) (18,-3.947549) (19,-4.123722) (20,-4.299868)};
 \node[right,Blue] at (20.1,-6.67) {$s=1$};
 \node[right,Sea] at (20.1,-1.61) {$s=2$};
 \node[right,Rust] at (20.1,-4.29) {$s=3$};
\end{tikzpicture}

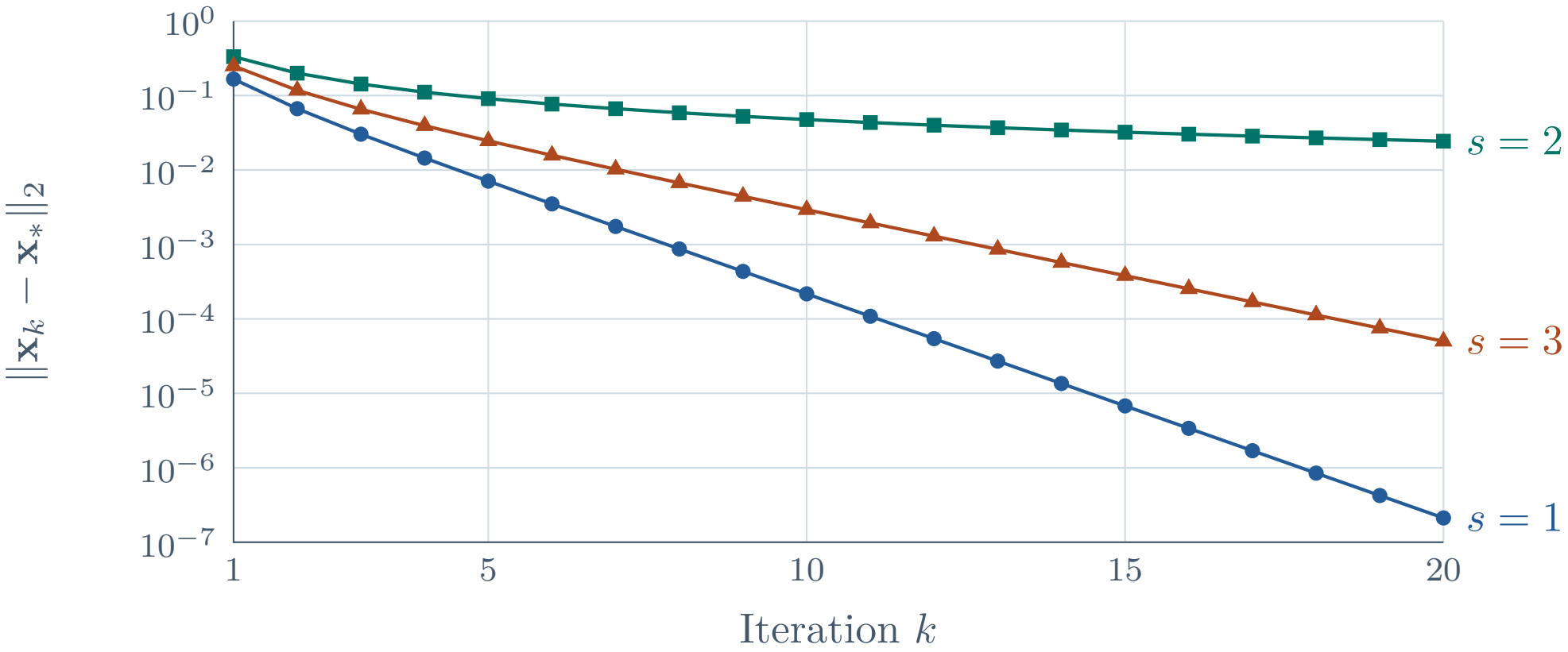
\captionof{figure}{Exact errors from \eqref{eq:family} on a logarithmic scale. With $s=2$ the error decays more slowly than in either neighboring case.}
\label{fig:rates}
\end{minipage}\end{center}

For $s=2$ the pair of oblique lines is a basis in $\exposed\setminus\suppset$. All four limiting leverages are $1/2$, yet the last two rows cannot both be chosen if precisely one parallel row is always included. For $s=3$ the parallel rows have limiting leverage $1/3$ each, the two oblique rows have $1/2$ each, and the all-oblique basis has strictly larger leverage product. Thus it drops out geometrically.

A small change between iterates can be misleading. For $s=2$ the remaining error is $1/(2k+1)$, while the change to the next fit is only $2/((2k+1)(2k+3))$.
\end{example}

\subsection{The centroid rule and continuity}\label{sec:simplex}
Suppose $n=m+1$ and every set of $m$ rows is independent. Each basis omits exactly one index. The distribution that omits each index with probability $1/(m+1)$ has uniform marginals, and it is the only such distribution. Hence
\begin{equation}\label{eq:centroid}
 \xv_*=\frac{1}{m+1}\sum_{i=1}^{m+1}\AAc_{-i}^{-1}\bv_{-i},
\end{equation}
where $-i$ denotes deletion of equation $i$. For an inconsistent system the intersection points are affinely independent. To see this, apply the affine residual $\av_i\tr\xv-b_i$ to an affine dependence. It vanishes at every vertex except the one omitting $i$, where it is nonzero by inconsistency, so that coefficient must be zero. The fit is the centroid of the resulting simplex.

For the three lines of Example~\ref{ex:lines}, the vertices are $(0,0)$, $(1,0)$ and $(0,2)$. Equation~\eqref{eq:centroid} gives the point $(1/3,2/3)$ marked in Figure~\ref{fig:centroid}. In the coordinates $u=2x$ and $y$, their centroid is $(2/3,2/3)$. Changing back to $x$ gives exactly the same limiting point.

\begin{example}{A centroid that escapes to infinity}\label{ex:escape}
Consider the three equations
\begin{equation}\label{eq:triangle}
             x+ty=1,\qquad x-ty=-1,\qquad y=0 .
\end{equation}
For $t\ne0$ the vertices are $(1,0)$, $(-1,0)$ and $(0,1/t)$. By \eqref{eq:centroid} the limiting fit is $(0,1/(3t))$. Thus the fit is unbounded as $t\to0$ even though $\AAc\tr\AAc=\diag(2,1+2t^2)$ stays well conditioned.

Figure~\ref{fig:escaping} shows what happens as the first two lines become parallel. Their intersection recedes along the $y$-axis. The other vertices remain fixed.
\begin{center}
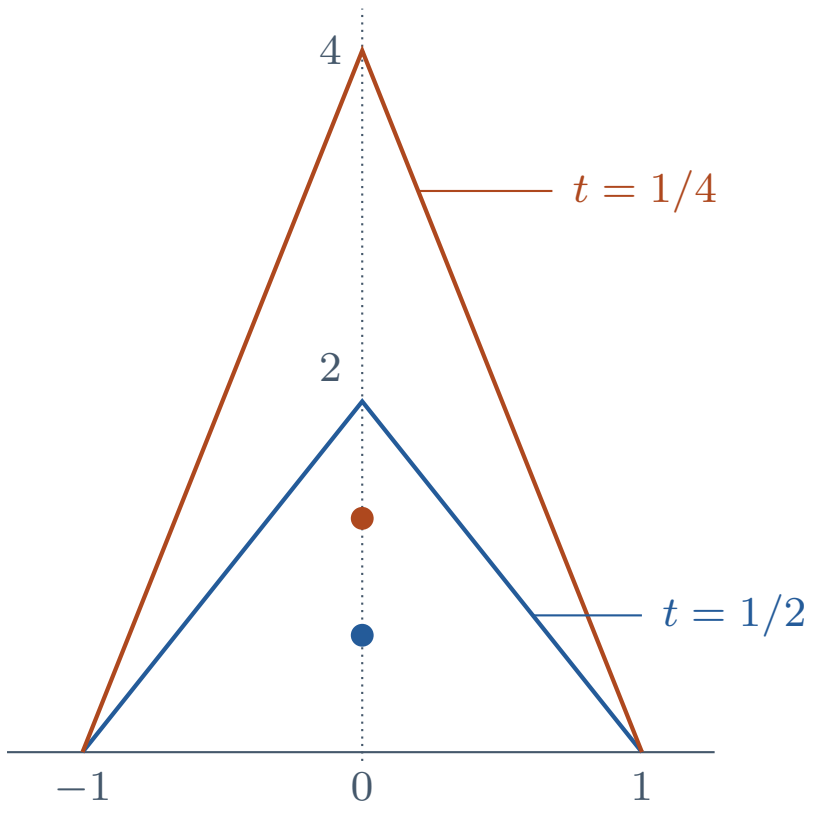
\begin{minipage}{\linewidth}\centering
\begin{tikzpicture}[font=\small]
\begin{scope}[x=1.85cm,y=1.16cm]
 \draw[Dim] (-1.27,0)--(1.26,0);
 \draw[Dim,densely dotted] (0,-.05)--(0,4.24);
 \draw[Blue,thick] (-1,0)--(0,2)--(1,0);
 \draw[Rust,thick] (-1,0)--(0,4)--(1,0);
 \fill[Blue] (0,2/3) circle (2.15pt);
 \fill[Rust] (0,4/3) circle (2.15pt);
 \node[left,Dim] at (0,4){\scriptsize $4$};
 \node[above left,Dim] at (0,2){\scriptsize $2$};
 \node[below,Dim] at (-1,0){\scriptsize $-1$};
 \node[below,Dim] at (1,0){\scriptsize $1$};
 \node[below,Dim] at (0,0){\scriptsize $0$};
 \draw[Rust,thin] (.20,3.20)--(.68,3.20);
 \node[Rust,right] at (.68,3.20){\scriptsize $t=1/4$};
 \draw[Blue,thin] (.61,.78)--(1.00,.78);
 \node[Blue,right] at (1.00,.78){\scriptsize $t=1/2$};
\end{scope}
\end{tikzpicture}
\captionof{figure}{The triangles in \eqref{eq:triangle} for $t=1/2$ and $t=1/4$. Halving $t$ doubles the height of the apex from $2$ to $4$ and that of the centroid from $2/3$ to $4/3$.}\label{fig:escaping}
\end{minipage}\end{center}
At $t=0$ the first two equations become $x=1$ and $x=-1$. Their weights agree at every step when $\MM_0=\II$. Averaging gives $x=0$, and the last equation gives $y=0$ exactly. The coefficient matrix still has rank two at $t=0$. What fails there is the strict subspace count \eqref{eq:strict}.
\end{example}

This discontinuity is forced by symmetry. Exactness and linearity in $\bv$ give translation equivariance, since replacing $\bv$ by $\bv+\AAc\zv$ adds $\zv$ to the fit. Together with coordinate equivariance this gives equivariance under invertible affine transformations. The next statement uses only this last property and independence of the ordering and scaling of the equations.

\begin{proposition}[An obstruction to continuity]\label{pr:obstruction}
Any rule on unordered hyperplanes that is equivariant under invertible affine transformations must return the centroid on a nondegenerate simplex. In dimension two no such rule is continuous on all full-column-rank three-equation systems.
\end{proposition}
\begin{proof}
Each permutation of the vertices extends to an affine symmetry permuting the facet hyperplanes. The fitted point must be fixed by all these symmetries, so its barycentric coordinates coincide. Every such rule therefore gives $(0,1/(3t))$ in Example~\ref{ex:escape} for $t\ne0$. No finite choice at $t=0$ can extend those values continuously.
\end{proof}

How sensitive is the rule at designs satisfying \eqref{eq:strict}?

\subsection{Perturbing a strict design}\label{sec:stability}
For a strict design the limit is a weighted least-squares fit with finite positive weights and all leverages equal to $m/n$. Perturbing the coefficients changes both the matrix and the balancing weights. The following identity accounts for both changes at once. Its hypothesis applies to any two positive weighted fits with the same leverage vector.

\begin{proposition}[Perturbations at matching leverages]\label{pr:perturb}
Consider two full column rank designs $\AAc,\widetilde{\AAc}\in\RR^{n\times m}$ with positive diagonal weight matrices $\WW,\widetilde{\WW}$. Define $\GG,\LL$ by \eqref{eq:WL} and use tildes for the second system. Write $\Delta\AAc=\widetilde{\AAc}-\AAc$ and $\Delta\LL=\widetilde{\LL}-\LL$. If $\diag(\AAc\LL)=\diag(\widetilde{\AAc}\widetilde{\LL})$, then
\begin{equation}\label{eq:isometry}
 \boxed{\displaystyle
 \|\widetilde{\GG}^{1/2}\Delta\LL\,\WW^{-1/2}\|_F
      =\|\widetilde{\WW}^{1/2}\Delta\AAc\,\GG^{-1/2}\|_F .}
\end{equation}
\end{proposition}
\begin{proof}
Write $\rv=\diag(\AAc\LL)$ and similarly for $\widetilde{\rv}$. Expanding the two squares in \eqref{eq:isometry} and using $\LL\WW^{-1}\LL\tr=\GG^{-1}$ and $\widetilde{\GG}\widetilde{\LL}=\widetilde{\AAc}\tr\widetilde{\WW}$ gives the same two terms in each,
\[
 C=\trace(\widetilde{\GG}\GG^{-1})
       -2\trace(\widetilde{\AAc}\tr\widetilde{\WW}\AAc\GG^{-1}).
\]
The remaining terms can be read from the diagonals by cycling the trace factors. In detail,
\begin{align*}
 \|\widetilde{\GG}^{1/2}\Delta\LL\,\WW^{-1/2}\|_F^2
 &= C+\trace(\widetilde{\WW}\WW^{-1}\widetilde{\LL}\tr\widetilde{\AAc}\tr)
 = C+\sum_i(\widetilde w_i/w_i)\widetilde r_i,\\
 \|\widetilde{\WW}^{1/2}\Delta\AAc\,\GG^{-1/2}\|_F^2
 &= C+\trace(\widetilde{\WW}\WW^{-1}\AAc\LL)
 = C+\sum_i(\widetilde w_i/w_i)r_i .
\end{align*}
Equality follows from the hypothesis.
\end{proof}

The change in coefficients can be finite. Rescaling either set of weights by a common factor changes the two sides by the same multiplier. With $\widetilde{\AAc}=\AAc$ the identity gives an immediate uniqueness proof for positive weighted fits with prescribed leverages. Lemma~\ref{le:separate} also handles limits with unbounded weight ratios.

For $\xv=\LL\bv$ and $\widetilde{\xv}=\widetilde{\LL}\bv$, apply the matrix on the left of \eqref{eq:isometry} to $\WW^{1/2}\bv$ to obtain
\begin{equation}\label{eq:pertfit}
 \|\widetilde{\xv}-\xv\|_{\widetilde{\GG}}
 \le \|\widetilde{\WW}^{1/2}\Delta\AAc\,\GG^{-1/2}\|_F\,\|\bv\|_{\WW}.
\end{equation}
To compare the limiting operators at two strict designs in ordinary units, apply the spectral norm bounds for the four weight and Gram matrix factors in \eqref{eq:isometry}. With $\wv$ denoting balancing weights we obtain
\begin{equation}\label{eq:ordinary}
 \|\widetilde{\LL}_*-\LL_*\|_F
 \le \Lambda(\widetilde{\AAc})\Lambda(\AAc)\|\Delta\AAc\|_F,\qquad
 \Lambda(\AAc)=\sqrt{\frac{\max_i w_i}{\lambda_{\min}(\GG)}}.
\end{equation}

\begin{continuedexample}{ex:escape}{Equality in the perturbation bound}
For $0<|t|\le 1/2$ let $\AAc(t)$ be the matrix in \eqref{eq:triangle}. The weights $(1,1,4t^2)$ give $\GG=\diag(2,6t^2)$ and leverage $2/3$ on each row. Hence
\[
 \LL_*(t)=\begin{pmatrix}
  1/2&1/2&0\\
  1/(6t)&-1/(6t)&2/3
 \end{pmatrix},
 \qquad \Lambda(\AAc(t))=\frac1{\sqrt6\,|t|}.
\]
For distinct $s,t$ in this range,
\[
 \frac{\|\LL_*(s)-\LL_*(t)\|_F}{\|\AAc(s)-\AAc(t)\|_F}
 =\frac{\sqrt2\,|1/s-1/t|/6}{\sqrt2\,|s-t|}
 =\Lambda(\AAc(s))\Lambda(\AAc(t)).
\]
Thus \eqref{eq:ordinary} is sharp even for finite changes. As $t\to0$, the weighted Gram matrix becomes ill conditioned while the unweighted one stays well conditioned.
\end{continuedexample}

\topic{A sharp local bound.}
The weights depend smoothly on the design near a strict system. To see this, choose their common factor so the log weights $\uv=\log\wv$ sum to zero. Differentiating \eqref{eq:prob} in $\uv$ gives
\[
   \frac{\partial p_J}{\partial u_i}=p_J\big((\ind_J)_i-r_i\big),
   \qquad D_{\uv}\rv=\operatorname{Cov}_{\pv}(\ind_J).
\]
This covariance matrix is positive definite on the subspace $\one^\perp$ of zero-sum vectors. Indeed, a null vector assigns the same total cost to every basis, since each has positive probability. If the individual row costs were nonconstant, let $I$ be the rows of lowest cost. By the ordered scan in the proof of Theorem~\ref{th:optimal}, every basis would contain $\rk(I)$ of these rows. Taking expectations would give $\rk(I)=(m/n)|I|<m$, contrary to \eqref{eq:strict} for the span of those rows.

The equation $\rv(\AAc,\uv)-(m/n)\one=0$ takes values in $\one^\perp$. The analytic implicit function theorem on this subspace now gives analytic log weights, hence an analytic operator $\LL_*(\AAc)$. Strictness persists locally because the ranks of the finitely many row subsets cannot decrease under sufficiently small perturbations. For related regularity results on scatter functionals see D\"umbgen et al.\ \cite[Section~6]{scatter}.

Set $\widetilde{\AAc}=\AAc+t\mathbf E$ in \eqref{eq:isometry}, divide by $|t|$ and let $t\to0$. With weights and norms now evaluated at the original design,
\begin{equation}\label{eq:differential}
 \|\GG^{1/2}D\LL_*(\AAc)[\mathbf E]\,\WW^{-1/2}\|_F
       =\|\WW^{1/2}\mathbf E\,\GG^{-1/2}\|_F .
\end{equation}
Thus the derivative preserves lengths in these coordinates. For a fixed right-hand side, the resulting first-order estimate is sharp. In fact,
\begin{equation}\label{eq:sharp}
 \max_{\|\WW^{1/2}\mathbf E\,\GG^{-1/2}\|_F=1}
 \|D\LL_*(\AAc)[\mathbf E]\,\bv\|_{\GG}=\|\bv\|_{\WW}.
\end{equation}
Indeed the linear isometry in \eqref{eq:differential} is onto, since its domain and range spaces both have dimension $mn$. Its weighted output can be any matrix of unit Frobenius norm. When $\bv\ne0$ a rank-one matrix with right singular vector parallel to $\WW^{1/2}\bv$ attains the bound. This maximum allows perturbations of all the coefficients. By weighted orthogonality, $\|\bv\|_{\WW}^2=\|\xv_*\|_{\GG}^2+\|\bv-\AAc\xv_*\|_{\WW}^2$.

\subsection{Stopping after a prescribed number of steps}\label{sec:stopping}
For each fixed $k$, \eqref{eq:Ty} with $\MM_0=\II$ gives an analytic function of the coefficients wherever the rows are nonzero and the columns independent. Each step involves only sums, products and inverses with nonvanishing denominators. What can happen to the sensitivity as $k$ grows?

\begin{continuedexample}{ex:escape}{Sensitivity after a finite number of steps}
Return to \eqref{eq:triangle}. By symmetry the first two weights agree. Let $\theta_k$ be either weight divided by the third. We minimize $2\theta_k[x^2+(ty-1)^2]+y^2$, giving $x_k=0$ and $y_k=2\theta_k t/(1+2\theta_k t^2)$. The last leverage is $1/(1+2\theta_k t^2)$. The other two share the remaining leverage equally. Hence \eqref{eq:weight} gives
\[
    \theta_1^{-1}=1+t^2,\qquad
    \theta_{k+1}^{-1}=\tfrac12\theta_k^{-1}+2t^2 .
\]
Subtracting $4t^2$ from both sides solves this recurrence by a geometric progression. With the Euclidean fit numbered one we obtain
\begin{equation}\label{eq:finite}
 \boxed{\displaystyle
   y_k(t)=\frac{2^kt}{1+3(2^k-1)t^2},\qquad y_k'(0)=2^k .}
\end{equation}
\begin{center}
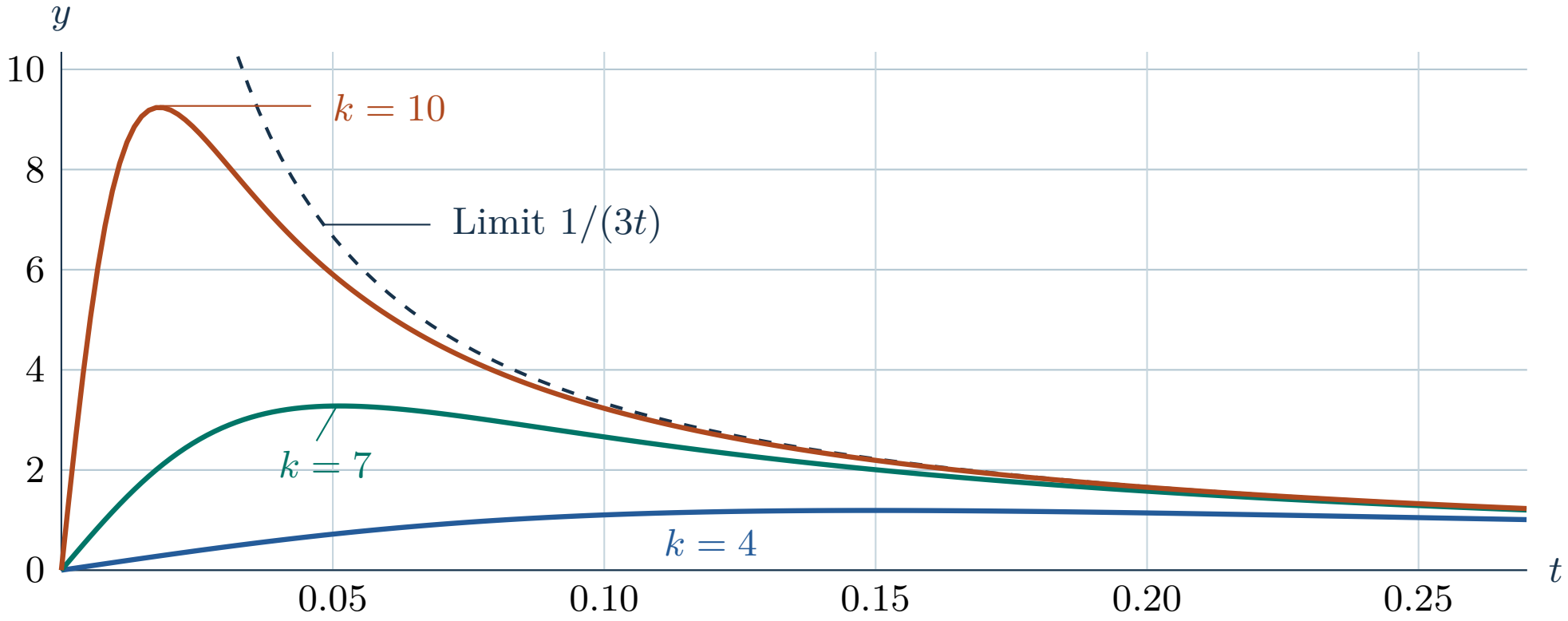
\begin{minipage}{\linewidth}
Figure~\ref{fig:stopping} shows how the fits approach the limiting curve away from the origin.
\par\smallskip\centering
\begin{tikzpicture}[x=45cm,y=.415cm,font=\footnotesize]
 \foreach \j in {0,2,4,6,8,10}{
  \draw[Hair] (0,\j)--(.27,\j);
  \node[left] at (0,\j){\j};
 }
 \foreach \i in {0.05,0.10,0.15,0.20,0.25}{
  \draw[Hair!75] (\i,0)--(\i,10.35);
  \node[below] at (\i,0){\i};
 }
 \draw[Ink] (0,10.35)--(0,0)--(.27,0);
 \node[Ink,above] at (0,10.45){$y$};
 \node[Ink,right] at (.271,0){$t$};
 \draw[Ink,dashed,thick] plot[domain=.0325:.27,samples=120] (\x,{1/(3*\x)});
 \foreach \k/\tone in {4/Blue,7/Sea,10/Rust}{
 \draw[\tone,very thick] plot[domain=0:.27,samples=200] (\x,{(2^\k)*\x/(1+3*((2^\k)-1)*\x*\x)});
 }
 \node[anchor=west,Rust] at (.047,9.25){$k=10$};
 \draw[Rust,thin] (.0181,9.27)--(.046,9.27);
 \node[anchor=west,Sea] at (.037,2.12){$k=7$};
 \draw[Sea,thin] (.047,2.58)--(.0507,3.27);
 \node[anchor=west,Blue] at (.108,.55){$k=4$};
 \node[anchor=west,Ink] at (.069,6.9){Limit $1/(3t)$};
 \draw[Ink,thin] (.068,6.9)--(.0483,6.9);
\end{tikzpicture}
\captionof{figure}{The second coordinate of the fit for \eqref{eq:triangle} after 4, 7 and 10 steps. The dashed curve gives the limit for $t>0$. Every finite curve passes through the origin.}\label{fig:stopping}
\end{minipage}\end{center}

The slope at zero doubles at each step. In fact $|y_k'(t)|\le 2^k$ for every $t$, so $2^k$ is the exact Lipschitz constant of this scalar function. For $t\ne0$ the relative error in the second coordinate is
\[
  \frac{|y_k(t)-y_*(t)|}{|y_*(t)|}
       =\frac{|1-3t^2|}{1+3(2^k-1)t^2}.
\]
At any fixed nonzero $t$ the error decreases geometrically. The transition from $y_k(t)\approx 2^k t$ to $y_k(t)\approx1/(3t)$ occurs on the scale $|t|\asymp 2^{-k/2}$ as $k$ increases. Thus no fixed number of steps gives small relative error for all small nonzero $t$.
\end{continuedexample}

For every design, stopping at a prescribed step preserves invariance under rescaling individual equations. Restarting at the identity after a change of coordinates can change a finite fit, as in Example~\ref{ex:lines}.

\section{Computing the limit from smaller systems}\label{sec:layers}
There may be exponentially many square subsystems, and the original iteration may take order $1/\epsilon$ steps for error $\epsilon$. We show that the limiting distribution in Theorem~\ref{th:limit} factors after a suitable ordering of the equations. This permits smaller solves, each direct or with geometric convergence.

The idea is to solve first for the directions on which many equations agree about the left-hand side, even though their right-hand sides may disagree. In \eqref{eq:fourlines} we would first average $x=1$ and $x=3$. Substituting $x=2$ into the last two equations leaves $y=b_3-2$ and $y=2-b_4$. Their average is $(b_3-b_4)/2$. This gives the limit directly. How can we find this order when the directions are less apparent?

The construction uses ideas from the principal partition of a matroid and from contraction, which counts new directions modulo an existing span \cite{fujishige,truong}. Here we derive both the groups and the fits within them from $\AAc$.

\subsection{Which equations should be solved first?}
Let $E=\{1,\ldots,n\}$. Recall that $\rk(S)$ is the rank of the rows indexed by $S$. Start with $I_0=\varnothing$. Suppose the rows in $I_{j-1}$ have already been treated. Of the remaining rows take a nonempty group $S_j$ minimizing the number of new independent directions per equation,
\begin{equation}\label{eq:density}
       \frac{\rk(I_{j-1}\cup S)-\rk(I_{j-1})}{|S|},
       \qquad \varnothing\ne S\subseteq E\setminus I_{j-1}.
\end{equation}
If there are ties, choose an \emph{inclusion-minimal} minimizer. This means that no nonempty proper subset of $S_j$ has the same minimum ratio. It does not require comparing the sizes of unrelated minimizers. Keep track of the accumulated rows, the number of new directions, the group size and their ratio by writing
\[
 I_j=I_{j-1}\cup S_j,\quad d_j=\rk(I_j)-\rk(I_{j-1}),\quad
 n_j=|S_j|,\quad \alpha_j=d_j/n_j .
\]
Stop at $I_q=E$. For the four lines in \eqref{eq:fourlines}, the first two rows have ratio $1/2$, as does the whole system. The smaller set must be taken first. After this choice the last two rows together add just one direction. The two successive values of $\alpha_j$ are therefore equal.

We give a polynomial search for \eqref{eq:density} below, assuming exact ranks.

Choose $d_j$ rows of $S_j$ extending the independent rows already chosen. Stack these $m$ rows in group order to form the nonsingular matrix $\RRm_0$. In the variables $\yv=\RRm_0\xv$, and after grouping the rows, the coefficient matrix has the form
\begin{equation}\label{eq:block}
  \CC=\AAc\RRm_0^{-1}=
  \begin{pmatrix}
     \CC_{11}&0&\cdots&0\\
     \CC_{21}&\CC_{22}&\cdots&0\\
     \vdots&\vdots&\ddots&\vdots\\
     \CC_{q1}&\CC_{q2}&\cdots&\CC_{qq}
  \end{pmatrix},\qquad \CC_{jj}\in\RR^{n_j\times d_j}.
\end{equation}
Every row of $S_j$ is spanned by the chosen rows through group $j$, which explains the zeros. The coordinates already determined by earlier groups occupy the first $d_1+\cdots+d_{j-1}$ columns. Deleting these columns from the first $j$ groups leaves only $\CC_{jj}$ and zero entries. Thus for $T\subseteq S_j$, the rank gained by adjoining $T$ to $I_{j-1}$ is the rank of the corresponding rows of $\CC_{jj}$.

We call a nonsquare block \emph{strict} if it satisfies \eqref{eq:strict} in its own dimensions. The superscript $[j]$ below will refer to a local fit on block $j$, keeping it distinct from step $k$ of the original iteration.

\begin{theorem}[Successive fits]\label{th:blocks}
One has $0<\alpha_1\le\cdots\le\alpha_q$ and $r_{*,i}=\alpha_j$ for $i\in S_j$. Write $\LL_*^{[j]}$ for the limiting operator on $\CC_{jj}$ alone, using the ordinary inverse for a square block. Then
\begin{equation}\label{eq:substitute}
  \boxed{\quad
    \yv_j=\LL_*^{[j]}\left(\bv_{S_j}-\sum_{h<j}\CC_{jh}\yv_h\right),
       \qquad \xv_*=\RRm_0^{-1}\yv .\quad}
\end{equation}
Every nonsquare diagonal block admits a positive definite Tyler shape unique up to scale. On each such block the fitting operators of the iteration converge geometrically.
\end{theorem}
\noindent Equation~\eqref{eq:substitute} is forward substitution with a fit at each step. The right-hand side passed to block $j$ has the contributions from all previously determined coordinates removed. Only the $d_j$ new coordinates remain to be found.

\begin{proof}
\emph{The individual blocks.} First, $\alpha_1>0$ by the nonzero-row hypothesis. For any nonempty $T\subseteq E\setminus I_j$, compare $S_j$ with $S_j\cup T$ in \eqref{eq:density}. Subtracting $d_j$ from the resulting inequality gives
\[
       \rk(I_j\cup T)-\rk(I_j)\ge\alpha_j|T|.
\]
Taking $T=S_{j+1}$ proves monotonicity. By inclusion minimality, every nonempty proper subset $T\subset S_j$ has rank in the diagonal block strictly greater than $\alpha_j|T|$. Thus no projected row vanishes. If a nonzero proper subspace of dimension $h$ contains a nonempty set $T$ of the projected rows, then $h\ge\rank((\CC_{jj})_T)>\alpha_j|T|$. This is \eqref{eq:strict} for that block. A square block can only be a singleton, since otherwise a single row would also attain ratio one. By Corollary~\ref{cor:equal}, the local limiting distribution $\pv_*^{[j]}$ is positive on all local bases and has constant marginal $\alpha_j$.

\emph{The global marginals.}
Choose one local basis independently in each block according to these distributions. The union is a basis by \eqref{eq:block}. Its marginal vector $\mathbf v$ has entries $\alpha_j$ on $S_j$. Every such basis attains $|J\cap I_j|=\rk(I_j)$ at all prefixes, so minimizes the sum of the costs $\log v_i$ by the prefix argument of Theorem~\ref{th:optimal}. Thus $\mathbf v$ satisfies the first-order condition for minimizing $\sum_i r_i\log r_i$ on $\poly$. Hence $\mathbf v=\rv_*$.

\emph{The joint distribution.} Under any distribution with marginals $\rv_*$, the expected number of selected rows through group $j$ is $\sum_{h\le j} n_h\alpha_h=\rk(I_j)$. No basis can contain more. Thus each basis of positive probability must attain the maximum at \emph{every} prefix, even at a tie between consecutive ratios. Subtraction shows that it selects exactly $d_j$ rows in $S_j$. By block triangularity these choices form a tuple $(J_1,\ldots,J_q)$ of local bases. The converse is immediate from the same triangular form, which also gives
\begin{equation}\label{eq:detprod}
  \det(\AAc_J)^2=\det(\RRm_0)^2\prod_{j=1}^q
                      \det((\CC_{jj})_{J_j})^2 .
\end{equation}
The row indices on the right are local to each block. In \eqref{eq:pstar} the factor $\det(\RRm_0)^2$ cancels upon normalization. Consequently, conditional on these tuples, the reference distribution is the product of the local unit-weight distributions $\pv^{0,[j]}$. Restricting the reference distribution to this event and renormalizing changes the objective by a constant independent of the candidate.

To see why the choices in different blocks are independent at the minimum, take any candidate distribution $\pv$ on the tuples and denote its distributions on the individual blocks by $\pv^{[j]}$. Insert and cancel their product inside the logarithm. Summing over tuples gives
\[
 D\left(\pv\middle\|\prod_j \pv^{0,[j]}\right)
   =D\left(\pv\middle\|\prod_j \pv^{[j]}\right)+\sum_j \kld{\pv^{[j]}}{\pv^{0,[j]}}.
\]
The first term is nonnegative, with equality precisely for independent choices. Each remaining term is minimized, subject to its prescribed row marginals, by $\pv_*^{[j]}$. These minima are attained simultaneously by the product, proving $\pv_*=\prod_j\pv_*^{[j]}$ in the tuple coordinates.

\emph{From probabilities to fits.} Solve a selected square system by forward substitution. The right-hand side at stage $j$ depends only on earlier choices. The local solution operator depends only on $J_j$. Independence allows us to take their expectations separately. The mean operator is $\LL_*^{[j]}$ by \eqref{eq:averages}, and the mean right-hand side is the expression in parentheses in \eqref{eq:substitute}. This proves the formula. Each strict block has a shape with positive probability on all its bases, so Theorem~\ref{th:rates} gives geometric convergence there.
\end{proof}

\topic{Consequence for computation.}
With $k$ steps per block the error is $O(\eta^k)$ for some $\eta<1$, by induction in \eqref{eq:substitute} with finitely many bounded factors. The intermediate fits can differ from the original $\xv_k$, since the block solves impose the order of the limiting equations from the outset. Every permitted ordering gives the same limiting fit by Theorem~\ref{th:blocks}.

\topic{A rank test for the original rate.}
Only equal ratios can create an ambiguity in the order. For each $j$ let $H_j$ be the union of groups with $\alpha_h<\alpha_j$. The original rate is geometric exactly when
\[
    \rk(H_j\cup S_j)-\rk(H_j)=d_j\qquad\text{for all }j.
\]
The left side counts how many directions $S_j$ would add if processed \emph{first} among the tied groups. The right side counts how many it added in the chosen order.
Indeed, a minimum-cost basis spans $H_j$ with its selected rows there. It can therefore select at most the left side from $S_j$, and scanning $S_j$ first within its tie attains this bound. If a bound exceeds $d_j$, this gives a basis in $\exposed\setminus\suppset$. Otherwise all counts are forced since $\sum_j d_j=m$, so every minimum-cost basis is a supported tuple. Apply Theorem~\ref{th:rates}.
\subsection{Relation to operator scaling}\label{sec:dm}
Hirai and Sakabe \cite[Lemmas~4.22--4.23]{hirai} obtain a Dulmage--Mendelsohn decomposition of a tuple of matrices from nested pairs of subspaces. For a tuple encoding the rows of $\AAc$, we can identify those pairs explicitly. Let $\ev_i$ be the $i$th coordinate vector in $\mathbb C^n$ and set $\mathbf B_i=\ev_i\av_i\tr$. We allow complex subspaces as in \cite{hirai}. The ranks of the real row matrices are unchanged.

Consider all pairs $X\subseteq\mathbb C^n$, $Y\subseteq\mathbb C^m$ satisfying
\[
    \uv^*\mathbf B_i\mathbf v=0
    \quad\text{for every }\uv\in X,\ \mathbf v\in Y,\ 1\le i\le n .
\]
Here the star denotes conjugate transpose. The convex hull of the points $(\dim X,\dim Y)$ is the polygon used in their construction. To find its upper boundary, let $S$ consist of the indices at which some vector in $X$ has a nonzero entry. Since $\uv^*\mathbf B_i\mathbf v=\overline{u_i}\,\av_i\tr\mathbf v$,
\[
 X\subseteq\operatorname{span}\{\ev_i:i\in S\},\qquad
 Y\subseteq\ker\AAc_S .
\]
For each $S$ both inclusions can be equalities simultaneously. At a maximizing pair for any positive $\lambda$ in the formula below, both must be equalities. Consequently, for $\lambda>0$,
\begin{equation}\label{eq:polygon}
 \max_{X,Y}\{\lambda\dim X+\dim Y\}
 = m+\max_{S\subseteq E}\{\lambda |S|-\rk(S)\}
 = m+\sum_{j=1}^q n_j(\lambda-\alpha_j)_+ ,
\end{equation}
where $a_+=\max(a,0)$. To verify the last equality, recall that a basis contains at most $\rk(S)$ rows of $S$. Taking expectations with respect to $\pv_*$ and applying Theorem~\ref{th:blocks} gives
\[
 \rk(S)\ \ge\ \sum_{i\in S}r_{*,i}
        =\sum_j\alpha_j|S\cap S_j|.
\]
This bounds the middle expression in \eqref{eq:polygon} by the last one. Equality holds for the union of the groups with $\alpha_j<\lambda$, since this is a prefix $I_\ell$ and $\rk(I_\ell)=\sum_{j\le\ell}d_j$.

Thus the points $(|I_j|,m-\rk(I_j))$ trace the upper boundary with successive slopes $-\alpha_j$. Combining consecutive groups with equal ratios gives the vertices of the coarse decomposition, in reverse order from \cite[Eq.~(4.25)]{hirai}. At a tie, the intermediate prefixes give a maximal chain along the edge. Indeed, a maximizing set strictly between $I_{j-1}$ and $I_j$ at $\lambda=\alpha_j$ would supply a nonempty proper subset of $S_j$ attaining the same ratio in \eqref{eq:density}.

For the four lines in \eqref{eq:fourlines}, the upper boundary is one segment from $(0,2)$ to $(4,0)$. The intermediate point $(2,1)$ separates the two equations for $x$ from the two that subsequently determine $y$. Replace both oblique normals by $(0,1)\tr$. The polygon is unchanged, but now \emph{either} pair of parallel rows can be processed first. The rank test holds and the convergence is geometric. The polygon alone therefore does not determine the rate.

For nonscalable tuples, Hirai and Sakabe \cite[Theorem~4.27 and the paragraph following its proof]{hirai} locate the projective accumulation points of discrete gradient descent in a unitary orbit of a scaling of the diagonal blocks. For continuous gradient flow they obtain convergence in projective space to a point of that orbit. Equation~\eqref{eq:polygon} identifies the common subspace construction. Our iteration \eqref{eq:weight} updates row weights. To recover the fit, \eqref{eq:substitute} uses the off-diagonal blocks $\CC_{jh}$ as well as the diagonal ones. They determine what must be subtracted from the right-hand side at each step.
\subsection{Computing the groups and the limiting fit}
We first give a polynomial-time procedure for finding the groups. At one stage write $I=I_{j-1}$ and $\Delta(S)=\rk(I\cup S)-\rk(I)$. We count operations assuming access to an exact rank oracle, that is, a routine returning the exact rank of any specified set of rows. The rank gained by adding a row can only decrease as the span already present grows. Equivalently, $\Delta$ is submodular,
\[
 \Delta(S)+\Delta(T)\ \ge\ \Delta(S\cup T)+\Delta(S\cap T).
\]
Subtracting $\alpha|S|$ preserves this inequality. For fixed $\alpha$, one can therefore minimize $\Delta(S)-\alpha|S|$ in polynomial time \cite{iwata}. Enforce nonemptiness by prescribing one member in turn and taking the best of the resulting minima.

Begin with $\alpha$ equal to the ratio of the entire remaining set. A negative minimum identifies a set whose ratio is smaller. Replace $\alpha$ by that ratio and repeat. A zero minimum proves that the current ratio is optimal. Each decrease visits a new fraction $a/b$ with $1\le a\le m$ and $1\le b\le n$, so there are at most $mn$ decreases. At the first zero minimum, with $\alpha=a/b$, select a smallest minimizer by minimizing over \emph{nonempty} remaining subsets $S$ the expression
\[
      (n+1)\big(b\Delta(S)-a|S|\big)+|S|.
\]
The expression in parentheses is a nonnegative integer. A change of one in it outweighs every possible change in $|S|$.

\begin{example}{Two rates of decay in an eight-row system}\label{ex:eight}
This system has three groups, two of which have the same ratio. It shows why a tie must be examined even when some bases disappear geometrically. Take four copies of $(0,0,1)$ followed by the rows
\[
      (1,0,0),\qquad (1,0,1),\qquad (1,1,1),\qquad (1,-1,-1).
\]
Each basis contains at most one of the first four rows. By Theorem~\ref{th:optimal}, $\rv_*$ minimizes the sum of squared leverages over $\poly$. The least possible sum is attained at
\[
           \rv_*=(1/4,1/4,1/4,1/4,1/2,1/2,1/2,1/2)\tr .
\]
Indeed, if the first group has total $a\le1$, the sum is at least $a^2/4+(3-a)^2/4$, minimized at $a=1$. Equality is attained by selecting one index from each of $\{1,2,3,4\}$, $\{5,6\}$ and $\{7,8\}$ independently and uniformly.

Every distribution attaining these marginals must select a first-group row. It can then select at most one of rows 5 and 6 by dependence, and hence exactly one by their total marginal. The resulting 16 bases all have determinant of absolute value one. Equation~\eqref{eq:pstar} assigns them equal probability, giving $\LL_*$ explicitly. Bases with no first-group row decay geometrically. Those containing a first-group row together with both rows 7 and 8 belong to $\exposed\setminus\suppset$. The ratios are $1/4,1/2,1/2$.

No iteration is needed to compute the limit. Equation~\eqref{eq:density} selects precisely the three groups above. In coordinates ordered as $z,x,y$, each group adds one direction. For a single column with coefficients $a_i\ne0$, the Euclidean distance fit is the mean of the individual solutions $b_i/a_i$ and already has equal leverages. Thus every block is solved in one step. Writing $\bar b=(b_1+b_2+b_3+b_4)/4$ gives
\begin{equation}\label{eq:exact8}
  z_*=\bar b,\qquad
  x_*=\tfrac12(b_5+b_6-\bar b),\qquad
  y_*=\tfrac12(b_7-b_8)-\bar b .
\end{equation}
\begin{samepage}
Indeed the last two candidate values of $y$ are $b_7-x_*-z_*$ and $x_*-z_*-b_8$, so the intermediate value $x_*$ cancels in their average. Figure~\ref{fig:block} relates the three fits to the polygon of Section~\ref{sec:dm}.

\begin{center}\begin{minipage}{\linewidth}\centering
\begin{tikzpicture}[font=\small]
\foreach \y/\tone/\rows/\expr/\var/\marg in {
  2.50/Sea/{1--4}/{$z=b_i$}/{$z$}/{$1/4$},
  1.25/Blue/{5, 6}/{$x=b_5$\\$x+z=b_6$}/{$x$}/{$1/2$},
  0/Rust/{7, 8}/{$x+y+z=b_7$\\$x-y-z=b_8$}/{$y$}/{$1/2$}}{
   \fill[\tone!7] (0,\y-.56) rectangle (8.18,\y+.56);
   \fill[\tone] (0,\y-.56) rectangle (.065,\y+.56);
   \node[\tone] at (.72,\y) {\rows};
   \node[anchor=west,align=left] at (1.54,\y) {\expr};
   \node[\tone] at (5.44,\y) {\var};
   \node at (7.28,\y) {\marg};
 }
 \foreach \x/\head in {.72/Rows,2.93/Equations,5.44/Solve for,7.28/Leverage}
   \node[font=\footnotesize\sffamily\bfseries,Ink] at (\x,3.43){\head};
 \begin{scope}[xshift=9.26cm,yshift=-.045cm,x=.638cm,y=.84cm]
  \fill[Blue!4] (0,0)--(0,3)--(4,2)--(8,0)--cycle;
  \draw[Dim,-{Latex[length=4pt]}] (0,0)--(8.66,0);
  \draw[Dim,-{Latex[length=4pt]}] (0,0)--(0,3.7);
  \node[Dim,above,font=\footnotesize] at (0,3.7) {$\dim Y$};
  \node[Dim,below,font=\footnotesize] at (2.06,-.05) {$\dim X$};
  \draw[Hair,dashed] (0,2)--(4,2)--(4,0) (0,1)--(6,1)--(6,0);
  \foreach \x in {0,4,6,8} \node[below,Dim,font=\scriptsize] at (\x,0) {$\x$};
  \foreach \y in {1,2,3} \node[left,Dim,font=\scriptsize] at (0,\y) {$\y$};
  \draw[Sea,very thick] (0,3)--(4,2) node[midway,above=2pt] {$-1/4$};
  \draw[Blue,very thick] (4,2)--(6,1);
  \draw[Rust,very thick] (6,1)--(8,0);
  \node[above right=2pt,Dim] at (5.75,1.15) {$-1/2$};
  \foreach \x/\y in {0/3,4/2,8/0} \fill[Ink] (\x,\y) circle (2pt);
  \draw[Ink,fill=white,thick] (6,1) circle (2.5pt);
 \end{scope}
\end{tikzpicture}

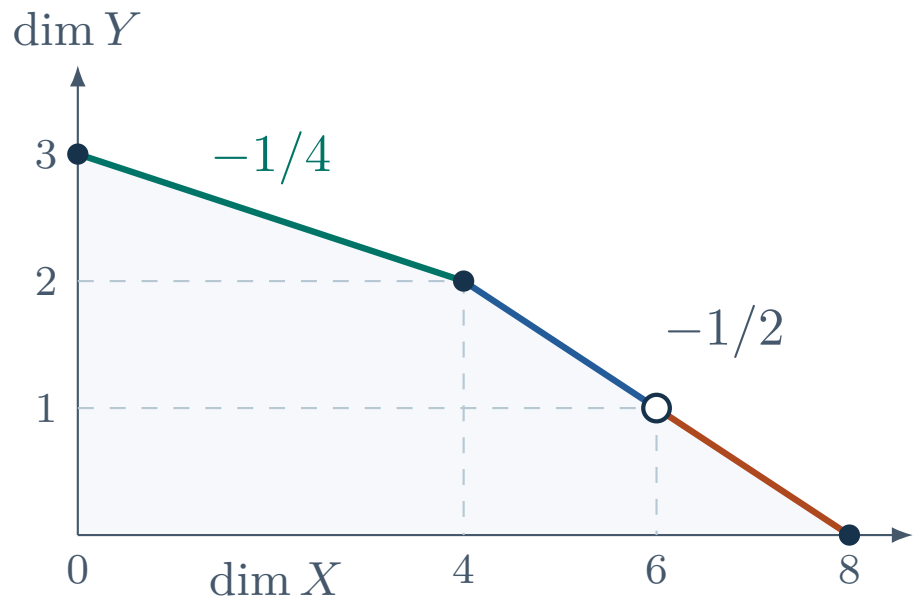
\captionof{figure}{The eight-row design. Each group contributes a segment of horizontal length $n_j$ and vertical drop $d_j$. The last two segments have the same slope. The open circle at $(6,1)$ separates the fit for $x$ from the fit for $y$ along a single edge of the polygon.}
\label{fig:block}
\end{minipage}\end{center}
\end{samepage}
The formula applies to every right-hand side. For $b_i=i$ the result is $(17/4,-3,5/2)\tr$. Computing the operator from \eqref{eq:exact8} also provides a reference independent of the determinant formula in Section~\ref{sec:convergence}.

The rank test explains why the original iteration is slow. For $S_3=\{7,8\}$, only the first four rows have strictly smaller ratio. Relative to those rows, $S_3$ adds two directions, whereas $d_3=1$. The test fails at that tie, and Theorem~\ref{th:rates} gives error of order $1/k$. Table~\ref{tab:eight} compares the original iteration with the explicit answer.

\begin{center}\begin{minipage}{\linewidth}\centering
\begin{tabular}{@{}lrrrr@{}}
\toprule
$k$ & 64 & 256 & 1024 & 4096\\
\midrule
$\|\LL_k-\LL_*\|_F$ & 0.0080693 & 0.0020143 & 0.00050337 & 0.00012583\\
$k\|\LL_k-\LL_*\|_F$ & 0.51643 & 0.51565 & 0.51545 & 0.51540\\
\bottomrule
\end{tabular}
\captionof{table}{Error for the eight-row system with $\MM_0=\II$. We update the logarithms of the subsystem probabilities in \eqref{eq:scale} and form the operator by \eqref{eq:averages}.}\label{tab:eight}
\end{minipage}\end{center}
When $k$ quadruples, the error falls by a factor close to four. The last row suggests that $k\|\LL_k-\LL_*\|_F$ may itself converge.
\end{example}
\section{The effect of a single measurement error}\label{sec:application}
Theorem~\ref{th:optimal} controls the diagonal of $\PP=\AAc\LL$. A measurement error in equation $j$ can affect every fitted value, so one might expect the off-diagonal entries to matter just as much. We give a condition under which the diagonal alone determines the largest possible change, both in the fitted data $\PP\bv$ and in the residuals $(\II-\PP)\bv$.

Fix the units of the measurements. If a vector of errors $\boldsymbol\epsilon$ has $\|\boldsymbol\epsilon\|_1\le1$, the worst change in any fitted value is
\[
  \|\PP\|_{1\to\infty}
     :=\sup_{\|\boldsymbol\epsilon\|_1\le1}\|\PP\boldsymbol\epsilon\|_\infty
     =\max_{i,j}|P_{ij}|.
\]
The triangle inequality gives the upper bound, attained by concentrating the unit error in a single measurement from a maximizing column. The same formula with $\II-\PP$ gives the worst residual change. Rescaling an equation preserves the fitted unknowns, but the errors must be expressed in the original units to compare these quantities.

We allow all averages of subsystem fits with arbitrary probabilities on $\basis$. This class contains $\mathcal L$ by \eqref{eq:averages} and compactness.

\begin{theorem}[Simultaneous minimax property]\label{th:minimax}
Suppose all nonsingular $m$-row submatrices of $\AAc$ have the same absolute determinant. Among $\PP=\AAc\LL$ with $\LL\in\conv\{\LL_J:J\in\basis\}$, the limiting rule simultaneously minimizes the two gains
\begin{equation}\label{eq:gains}
  \|\PP\|_{1\to\infty},\qquad
  \|\II-\PP\|_{1\to\infty}.
\end{equation}
The optimal values are $\max_i r_{*,i}$ and $1-\min_i r_{*,i}$. If \eqref{eq:weak} also holds, it minimizes both over \emph{all} linear exact rules $\LL\AAc=\II$, with values $m/n$ and $1-m/n$. We make no uniqueness claim here.
\end{theorem}
\begin{proof}
For a single basis, let $\PP_J=\AAc\LL_J$. Its columns outside $J$ vanish. The coefficients in a row of $\AAc\AAc_J^{-1}$ are ratios of determinants obtained by replacing a row of $\AAc_J$. Thus all entries of $\PP_J$ have absolute value at most one. Moreover a selected row $i$ of $\PP_J$ is exactly $\ev_i\tr$. Averaging over any distribution on $\basis$ with marginal $\rv$ yields
\[
   |P_{ij}|\le\Pr(j\in J)=r_j,\qquad
   |(\II-\PP)_{ij}|\le\Pr(i\notin J)=1-r_i .
\]
Both inequalities are equalities on the diagonal. Hence the two gains are the maximum diagonal entry and one minus the minimum diagonal entry. The proof of Theorem~\ref{th:optimal} minimizes $\sum_i f(r_i)$ over all $\rv\in\poly$. Use $f(t)=t^p$ and $f(t)=(1-t)^p$ for $p>1$, take $p$th roots and let $p\to\infty$.

For any linear exact rule $\trace(\AAc\LL)=\trace(\LL\AAc)=m$. The largest absolute entry of a square matrix is at least the absolute mean of its diagonal entries. The two trace lower bounds are attained under \eqref{eq:weak} by Corollary~\ref{cor:equal}.
\end{proof}

\begin{example}{Why the determinant hypothesis matters}\label{ex:det}
Take $x=b_1$ and $2x=b_2$. Give the first equation probability $p$ and the second $1-p$. Then
\[
 \PP=\begin{pmatrix}p&(1-p)/2\\2p&1-p\end{pmatrix},\qquad
 \|\PP\|_{1\to\infty}=\|\II-\PP\|_{1\to\infty}=\max\{2p,1-p\}.
\]
The limiting rule averages the two individual solutions, so $p=1/2$ and both gains are one. With errors measured in the displayed units, $p=1/3$ reduces both gains to $2/3$. Here balancing the diagonal alone misses the effect of the entry $2p$.
\end{example}
\subsection{An application to relative elevations}\label{sec:network}
A measurement on an oriented edge $i\to j$ gives a noisy difference $x_j-x_i$ of elevations. Fix one elevation at zero. The row for this edge has a $+1$ at the head and a $-1$ at the tail, omitting the reference vertex. For a connected graph, the bases are the spanning trees. A cycle gives dependent rows, and expansion along the column of a leaf other than the reference vertex proves by induction that each tree has determinant $\pm1$.

Thus $\pv^0$ in \eqref{eq:pstar} is uniform on trees. The limit first balances the edge inclusion probabilities and then maximizes $-\sum_J p_J\log p_J$ among distributions giving these marginals. This connects the fit to work on fairest spanning trees \cite{fair}, graph Laplacian determinants \cite{lap} and averages of tree solutions \cite{pairs}.

\begin{samepage}
\begin{example}{Two survey loops with a common edge}\label{ex:survey}
In Figure~\ref{fig:network} the central edge belongs to both loops. How does its influence compare with that of an edge on the outside?
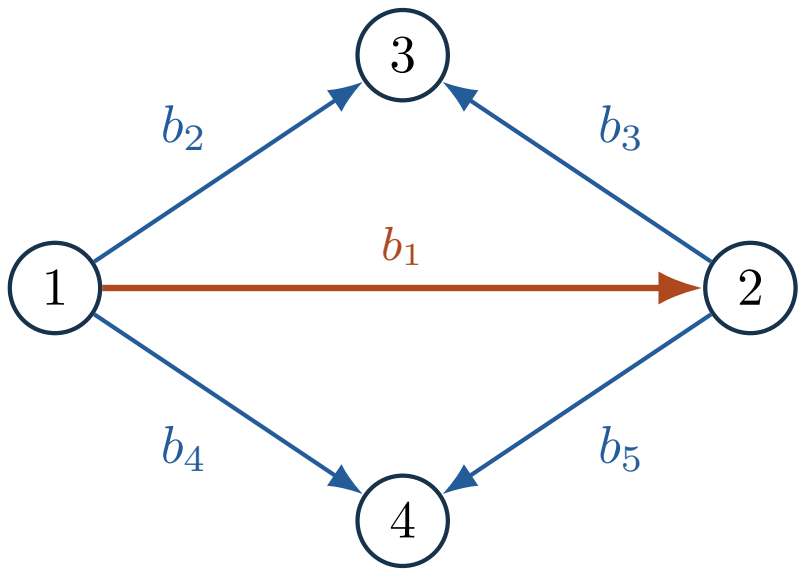
\begin{center}\begin{minipage}{\linewidth}\centering
\begin{tikzpicture}[font=\small,>=Latex]
 \coordinate (a) at (0,0); \coordinate (b) at (4.6,0);
 \coordinate (c) at (2.3,1.54); \coordinate (d) at (2.3,-1.54);
 \foreach \n/\lab in {a/1,b/2,c/3,d/4}{
   \node[draw=Ink,thick,fill=white,circle,minimum size=17pt,inner sep=0pt] (\n N) at (\n) {\lab};}
 \draw[->,Rust,very thick] (aN)--node[above,font=\footnotesize]{$b_1$}(bN);
 \draw[->,Blue,thick] (aN)--node[above left]{$b_2$}(cN);
 \draw[->,Blue,thick] (bN)--node[above right]{$b_3$}(cN);
 \draw[->,Blue,thick] (aN)--node[below left]{$b_4$}(dN);
 \draw[->,Blue,thick] (bN)--node[below right]{$b_5$}(dN);
 \node[anchor=west] at (5.8,.12) {$\displaystyle \AAc=
   \begin{pmatrix}1&0&0\\0&1&0\\-1&1&0\\0&0&1\\-1&0&1\end{pmatrix},
   \qquad \xv=\begin{pmatrix}x_2\\x_3\\x_4\end{pmatrix}$};
\end{tikzpicture}
\captionof{figure}{Two triangular survey loops with a common edge. Vertex 1 is the reference. A row records the elevation at the arrowhead minus that at the tail.}
\label{fig:network}
\end{minipage}\end{center}

There are four trees containing the central edge. Choose one of the two edges incident to vertex 3 and one of the two incident to vertex 4. Without the central edge we must delete one edge of the outer cycle, giving four more trees. Under ordinary least squares the eight trees are equally likely, so the central edge has leverage $1/2$. The four outer edges share the remaining leverage $3-1/2$ equally, giving $5/8$ each.

Assign weight $t$ to the central edge and weight one to the others. The four trees containing it now have total unnormalized weight $4t$ and the remaining four have total weight $4$. The central leverage becomes $t/(1+t)$. Setting this equal to $3/5$ gives $t=3/2$, and symmetry then gives $3/5$ on every edge. Theorem~\ref{th:optimal} identifies this fit with the limit.

The second column below gives the three \emph{elevations} when only the central measurement is in error by one. The final two columns give worst changes in the five \emph{differences} and their residuals, allowing the unit error on any edge.

\begin{center}\begin{minipage}{\linewidth}\centering
\begin{tabular}{@{}lccc@{}}
\toprule
Rule & Fit for $\bv=\ev_1$ & Worst fitted change & Worst residual change\\
\midrule
Ordinary least squares & $(1/2,1/4,1/4)\tr$ & $5/8$ & $1/2$\\
Limiting fit & $(3/5,3/10,3/10)\tr$ & $3/5$ & $2/5$\\
\bottomrule
\end{tabular}
\end{minipage}\end{center}

Balancing gives the central measurement \emph{more} influence. The worst gain over all edges falls because the other four measurements initially had larger leverage. This optimality concerns an adversarial error budget. Equal independent error variances still favor ordinary least squares for covariance minimization.
\end{example}
\end{samepage}


\begingroup
\fontsize{10.3}{12.4}\selectfont
\phantomsection

\endgroup
\end{document}